\documentclass[10pt,leqno]{amsart}

\usepackage{iftex}
\ifPDFTeX
  \usepackage[T2A,T1]{fontenc}
  \usepackage[utf8]{inputenc}
\else
  \usepackage[no-math]{fontspec}
  \newfontfamily\CyrillicFace{LibertinusSerif-Regular.otf}
  
\fi
\usepackage[russian,english]{babel}
\usepackage{amsmath,jamtimes,microtype}
\ifPDFTeX
  \ifnum\pdfoutput>0 \pdfmapfile{+jtm.map}\fi
\else
  \AtBeginDvi{

  }
\fi
\usepackage{etoolbox}
\usepackage{enumitem}
\usepackage[paperwidth=459.36bp,paperheight=707.04bp,textwidth=360pt,
  textheight=552pt,top=80pt,hcentering,headheight=13pt,
  headsep=19pt,footskip=28pt]{geometry}
\makeatletter
\newcommand{\hyper@nopatch@bib}{}
\makeatother
\usepackage[hypertexnames=false,hidelinks,bookmarksdepth=4]{hyperref}
\usepackage{bookmark}
\newcommand{\outlineentry}[3]{\IfRefUndefinedExpandable{#2}{}{\bookmark
  [level=#1,dest=\getrefbykeydefault{#2}{anchor}{}]{#3}}}
\numberwithin{equation}{section}
\makeatletter
\patchcmd{\@typesizes}{{10}{12}}{{10}{14.4}}{}{}
\patchcmd{\@typesizes}{{8}{10}}{{8}{9.5}}{}{}
\normalsize
\linespacing=\baselineskip
\renewcommand{\@settitle}{\global\topskip79pt\relax
  \begingroup\centering\normalfont\normalsize
  \MakeUppercase{\@title}\par\endgroup}
\renewcommand{\@setauthors}{\begingroup\centering
  \vskip14pt{\footnotesize\itshape By\par}
  \vskip6pt{\normalsize\scshape\author@andify\authors\authors\par}
  \vskip5pt\endgroup}
\patchcmd{\abstract}{\normalfont\Small}{\normalfont\footnotesize}{}{}
\patchcmd{\abstract}{\scshape\abstractname}{\bfseries\abstractname}{}{}
\patchcmd{\@maketitle}{\dimen@34\p@}{\dimen@23\p@}{}{}
\renewcommand{\@secnumfont}{\bfseries}
\renewcommand{\@seccntformat}[1]{\csname the#1\endcsname\quad}
\renewcommand{\section}{\@startsection{section}{1}{15pt}
  {-23pt plus -3pt minus -2pt}{12pt plus 2pt minus 1pt}
  {\normalfont\fontsize{12}{15}\selectfont\bfseries\raggedright}}
\renewcommand{\subsection}{\@startsection{subsection}{2}{15pt}
  {13pt plus 2pt minus 1pt}{-0.65em}
  {\normalfont\normalsize\bfseries}}
\renewcommand{\paragraph}{\@startsection{paragraph}{4}{15pt}
  {9pt plus 2pt minus 1pt}{-0.65em}
  {\normalfont\normalsize\itshape}}
\renewcommand{\@bibtitlestyle}{\@startsection{section}{1}{\z@}
  {18pt plus 2pt minus 2pt}{10pt plus 1pt}
  {\centering\normalfont\small\scshape}*{\refname}}
\patchcmd{\ps@headings}{\rlap{\thepage}}{\rlap{\normalsize\thepage}}{}{}
\patchcmd{\ps@headings}{\llap{\thepage}}{\llap{\normalsize\thepage}}{}{}
\renewcommand{\ps@firstpage}{\ps@empty
  \def\@oddfoot{\normalfont\normalsize\hfil\thepage\hfil}
  \let\@evenfoot\@oddfoot}
\g@addto@macro\@adjustvertspacing{
  \abovedisplayskip=7.1pt plus 2pt minus 1.5pt
  \belowdisplayskip=\abovedisplayskip
  \abovedisplayshortskip=3.5pt plus 1.5pt minus 1pt
  \belowdisplayshortskip=5pt plus 1.5pt minus 1pt
  \jot=1pt}
\makeatother
\newtheoremstyle{result}{10pt plus 2pt minus 2pt}{7pt plus 2pt minus 1pt}
  {\itshape}{15pt}{\bfseries}{.}{.5em}{}
\theoremstyle{result}
\newtheorem{theorem}{Theorem}[section]
\newtheorem{proposition}[theorem]{Proposition}
\newtheorem{lemma}[theorem]{Lemma}

\ifPDFTeX
  \newcommand{\ru}[1]{{\fontfamily{cmr}\selectfont\foreignlanguage{russian}{#1}}}
\else
  \newcommand{\ru}[1]{{\CyrillicFace #1}}
\fi
\newcommand{\iu}{\mathrm{i}}
\newcommand{\RR}{\mathbb R}
\newcommand{\CC}{\mathbb C}
\newcommand{\NN}{\mathbb N}
\newcommand{\ZZ}{\mathbb Z}
\newcommand{\TT}{\mathbb T}
\newcommand{\avg}[2]{\langle #2\rangle_{#1}}
\newcommand{\op}[1]{\mathsf{#1}}
\newcommand{\ephase}[1]{\mathrm e\!\left(#1\right)}
\newcommand{\ind}{\mathbf 1}
\newcommand{\msupp}{\operatorname{supp}}
\newcommand{\mdist}{\operatorname{dist}}
\setlist{itemsep=6pt,topsep=6pt,parsep=0pt}
\title[Ul'yanov's rearrangement problem]
{The solution to Ul'yanov's problem on~rearrangements~of~Fourier~series}
\author[K.~Castillo]{K.~Castillo}
\address{CMUC, Department of Mathematics, University of Coimbra, 3000-143 Coimbra, Portugal}
\email{math@keniercastillo.com}

\author[S.~Serra-Capizzano]{S.~Serra-Capizzano}
\address{Department of Science and High Technology, University of Insubria,
Como, Italy}
\address{Division of Scientific Computing, Department of Information Technology,
Uppsala University, Uppsala, Sweden}
\address{Vanguard Center, Mohammed VI Polytechnic University, Rabat, Morocco}
\email{s.serracapizzano@uninsubria.it}
\date{}

\begin{document}
\frenchspacing
\begin{abstract}
Can the Fourier series of every continuous periodic function be rearranged
to converge uniformly? We prove that the answer is no.
In the space of continuous real-valued functions on the unit circle
with the uniform norm, there is a residual set of functions for which
every rearrangement has unbounded partial sums at each point of a dense
set that may depend on the order. This gives the example sought by
P.~L.~Ul'yanov in 1964. The result holds whether opposite frequencies
are paired or ordered separately. For any prescribed bound there is
a real trigonometric polynomial of uniform norm one such that every
ordering of its harmonics has a partial sum whose uniform norm exceeds
that bound.
\end{abstract}

\maketitle

\section{Introduction and main results}

In 1944 Men'shov \cite[Section~1]{Menshov} constructed a continuous $2\pi$-periodic
function whose Fourier partial sums have no everywhere convergent
subsequence. In 1962, in answer to a question of P.~L.~Ul'yanov,
Stechkin \cite{Stechkin} constructed a continuous function whose Fourier
series diverges at some points but converges uniformly after rearrangement. In 1964 Ul'yanov \cite[Section~9, item~5]{Ulyanov} returned to
Men'shov's construction. In Verblunsky's translation
\cite[Section~9, item~5]{UlyanovEN} he asks whether one can find
\begin{quote}\itshape
such a series for which every rearrangement of the terms diverges
at least at one point (or is not uniformly convergent on $[0,2\pi]$)?
\end{quote}
The Russian phrase
\ru{«после каждой перестановки членов расходящимся хотя бы в одной точке»}
allows the point of divergence to depend on the order.
Chobanyan, Giorgobiani and Tarieladze \cite[Section~3]{CGT} later stated
as a conjecture that every continuous periodic function admits a uniformly
convergent rearrangement of its Fourier series.

We identify $\TT=\RR/\ZZ$ with the unit circle
\mbox{$\mathbb S^1=\{z\in\CC:|z|=1\}$} by $x+\ZZ\mapsto\exp(2\pi\iu x)$
and use normalized Lebesgue measure on $\TT$. For compact $X$
we equip $C(X,\RR)$ and \mbox{$C(X)=C(X,\CC)$} with the uniform norm
\mbox{$\|f\|_\infty=\max_{x\in X}|f(x)|$}.
A $G_\delta$ set is a countable intersection of open sets.
A set is residual if it contains a dense $G_\delta$ set.
For $f\in L^1(\TT)$ write
\[
 \ephase{x}=\exp(2\pi\iu x),\quad
 \widehat f(j)=\int_{\TT} f(x)\ephase{-jx}\,dx,\quad j\in\ZZ.
\]
The spectrum of $f$ is $\{j\in\ZZ:\widehat f(j)\ne0\}$.
Ul'yanov \cite[Equations~(1) and~(7)]{Ulyanov57} permutes the harmonics
\[
 \op{A}_j(f,x)=\widehat f(j)\ephase{jx}+\widehat f(-j)\ephase{-jx},
 \quad j\in\NN=\{1,2,\ldots\},
\]
keeping sine and cosine together. For a permutation $\sigma$ of $\NN$ and a
bijection \mbox{$\tau\colon\NN\to\ZZ$} put
\[
 \op{S}_m^\sigma f(x)=\widehat f(0)+\sum_{j=1}^m\op{A}_{\sigma(j)}(f,x),\quad
 U_m^\tau f(x)=\sum_{j=1}^m\widehat f(\tau(j))\ephase{\tau(j)x},\quad m\in\NN.
\]

\begin{theorem}\label{thm:continuous}
\outlineentry{2}{thm:continuous}{Theorem 1.1. Rearranged Fourier series}
There is a dense $G_\delta$ set $\mathcal R\subset C(\TT,\RR)$ such that
for every $f\in\mathcal R$, every permutation $\sigma$ of $\NN$ and every
bijection $\tau\colon\NN\to\ZZ$, the sets
\[
 \left\{x\in\TT:\sup_{m\ge1}|\op{S}_m^\sigma f(x)|=\infty\right\},\quad
 \left\{x\in\TT:\sup_{m\ge1}|U_m^\tau f(x)|=\infty\right\}
\]
are dense $G_\delta$ sets in $\TT$.
\end{theorem}

For each $f\in\mathcal R$, the function $F(t)=f(t/(2\pi))$ gives
the example sought by Ul'yanov. In every order its Fourier series
diverges at some point, so no rearrangement converges uniformly.
For the natural order, Carleson's theorem \cite{Carleson1966} implies
that the dense $G_\delta$ set on which the partial sums are unbounded
has Lebesgue measure zero.
We also construct a continuous function whose Fourier series diverges
somewhere in every order and whose natural partial sums have no
everywhere convergent subsequence.

For $g\in C(\TT,\RR)$ let $T_n(g)=(\widehat g(j-k))_{0\le j,k<n}$.
By \cite[Corollary~2.1 and Theorem~4.1]{BEGMSV}, the eigenvalues of
this Toeplitz matrix can be labelled so that
$$
 \lim_{n\to\infty}\max_{0\le j<n}|\lambda_{j,n}(g)-g(j/n)|=0 .
$$
Since $T_n(g)$ is Hermitian and $g$ is continuous, its operator norm
$\max_{0\le j<n}|\lambda_{j,n}(g)|$ tends to $\|g\|_\infty$.
For $f\in\mathcal R$ and every permutation $\sigma$ of $\NN$, taking
$g=\op{S}_m^\sigma f$ with $m$ fixed and using Theorem~\ref{thm:continuous} gives
$$
 \sup_{m\ge1}\lim_{n\to\infty}\|T_n(\op{S}_m^\sigma f)\|
 =\sup_{m\ge1}\|\op{S}_m^\sigma f\|_\infty=\infty .
$$

Theorem~\ref{thm:continuous} also answers a question of Hamm, Hayes
and Petrosyan \cite[Problem~3]{HHP19}. They ask whether the
Fourier series of every element of a reduced group $C^*$-algebra
can be rearranged to converge in operator norm.

Let $\Gamma$ be a countable discrete group with identity $e$.
On the coordinate vectors of $\ell^2(\Gamma)$ the left regular
representation acts by $V_g\delta_h=\delta_{gh}$. The reduced group
$C^*$-algebra $C_r^*(\Gamma)$ is the closure of
$\operatorname{span}\{V_g:g\in\Gamma\}$ in the operator norm $\|\cdot\|$.
The Fourier coefficient of $A\in C_r^*(\Gamma)$ at $g$ is $(A\delta_e)_g$.

For $\ZZ$ the answer is negative. The unitary map from $\ell^2(\ZZ)$
onto $L^2(\TT)$ sending $\delta_j$ to $\ephase{jx}$ identifies
$C_r^*(\ZZ)$ with $C(\TT)$ and the shift $V=V_1$ with multiplication
by $\ephase{x}$. Thus $A=f(V)$ acts by multiplication by $f$ and
$(A\delta_0)_j=\widehat f(j)$.\footnote{\small
In \cite[Section~III]{HHP19} the right shifts satisfy $U_g\delta_h=\delta_{hg}$.
Inversion $J\delta_h=\delta_{h^{-1}}$ gives $JU_gJ=V_{g^{-1}}$ and
$\langle JAJ\delta_g,\delta_e\rangle=\langle A\delta_{g^{-1}},\delta_e\rangle$.
For $A=f(V)$ on $\ZZ$, the formula after \cite[Equation~(4)]{HHP19} gives $\widehat f(-j)$
or its conjugate, depending on the inner product convention. By reflection
or conjugation the sum has norm $\|U_m^{-\tau}f\|_\infty$, where $(-\tau)(j)=-\tau(j)$.}
By Theorem~\ref{thm:continuous}, for $f\in\mathcal R$ and every $\tau$,
\[
 \sup_{m\ge1}\left\|\sum_{j=1}^m\widehat f(\tau(j))V^{\tau(j)}\right\|
 =\sup_{m\ge1}\|U_m^\tau f\|_\infty=\infty .
\]
Mei and Vargas-Loaiza \cite[Theorem~1.4(ii) and Remark~1.6]{MV}
obtain operator norm convergence along a subsequence for $\ZZ$.

The answer to \cite[Problem~3]{HHP19} is also negative for every countable discrete group $\Gamma$
with an element $g$ of infinite order. Let $\langle g\rangle=\{g^j:j\in\ZZ\}$
be the cyclic subgroup generated by $g$. On each $\ell^2(\langle g\rangle h)$
the operator $V_g$ acts as the bilateral shift $V_g\delta_{g^jh}=\delta_{g^{j+1}h}$.
For $f\in\mathcal R$, uniform approximation by trigonometric polynomials gives
$A=f(V_g)\in C_r^*(\Gamma)$, $(A\delta_e)_{g^j}=\widehat f(j)$
and $(A\delta_e)_h=0$ for $h\notin\langle g\rangle$.
Each enumeration of $\Gamma$ induces an order on $\langle g\rangle$,
so the argument for $\ZZ$ applies on each coset.
In the convention of \cite{HHP19} the corresponding element is $JAJ=f(U_{g^{-1}})$.

Hamm, Hayes and Petrosyan \cite[Theorem~3.1]{HHP} gave seven equivalent
formulations of the conjecture. They suggested that convergence in the
weak operator topology might be easier to prove.
For a permutation $\rho$ of $\ZZ$, let $\tau$ enumerate
$\rho(0),\rho(1),\rho(-1),\ldots,\rho(j),\rho(-j),\ldots$.
The partial sums in \cite[Section~2]{HHP} satisfy
\[
 S_{\rho,N}[f](x)=\sum_{|j|\le N}\widehat f(\rho(j))\ephase{\rho(j)x}
 =U_{2N+1}^\tau f(x),\quad N\ge0 .
\]
Since $\|U_{m+1}^\tau f-U_m^\tau f\|_\infty
=|\widehat f(\tau(m+1))|\le\|f\|_\infty$,
Theorem~\ref{thm:continuous} gives
$\sup_{N\ge0}\|S_{\rho,N}[f]\|_\infty=\infty$ for $f\in\mathcal R$.
Thus no permutation $\rho$ yields uniform convergence for
$f\in\mathcal R$. This answers \cite[Problem~1]{HHP} in the
negative. Moreover, condition~\textup{(iv)} of
\cite[Theorem~3.1]{HHP} fails, and hence so do the other six
equivalent conditions.

In Theorem~\ref{thm:continuous} $f$ is independent of the order.
For each prescribed order Olevskii \cite{Olevskii} obtained divergence
at a point for a continuous function $f$ depending on the order.
Konyagin \cite[Theorem~1]{Konyagin90} obtained such a function with
$\omega(f,\delta)=O\big((\log(1/\delta))^{-1/3}\big)$ as $\delta\downarrow0$,
where $\omega(f,\delta)=\sup_{|h|\le\delta}\|f(\cdot+h)-f\|_\infty$.

Pogosyan \cite{Pogosyan} found an $L^1$ function with partial sums
unbounded in $L^1$ in every order. For continuous $f$ every order
gives convergence in $L^2$, hence in $L^1$.

In 1986 R\'ev\'esz \cite[Theorems~1 and~5]{Revesz} announced that every
continuous function admits a rearrangement of its Fourier series whose
partial sums converge almost everywhere and have a uniformly convergent
subsequence.
K\"orner \cite{Korner} obtained unbounded partial sums almost everywhere
by ordering the nonzero Fourier coefficients by decreasing modulus.
Nielsen \cite[Theorem~1.1 and Corollary~1.3]{Nielsen} proved this for
a residual set in $C(G,\CC)$ on every infinite compact abelian group
$G$, regardless of ties.

Pecherskii \cite[Theorem~2]{Pecherskii} proved that uniform convergence of
$\sum_{j\ge1}\varepsilon_j\op{A}_j(f,\cdot)$ for almost all choices
of independent symmetric signs suffices for a uniformly convergent
rearrangement. R\'ev\'esz \cite[Theorem~2 and Corollary to Theorem~4]{Revesz94}
showed that this condition is unnecessary and that
$\sum_{j\ge1}|\widehat f(j)|^2\log j<\infty$ suffices for real $f$.

Chobanyan, Giorgobiani and Tarieladze \cite[Theorem~3.5 and Remark~3.6]{CGT}
proved that it suffices, for each prescribed order, to find signs giving
uniform convergence in that order. Their conjecture that such signs always
exist fails even for a series converging uniformly in the natural order
\cite[Remark~6(c)]{Tarieladze},~\cite{CCGT}.

The question of uniform convergence has a finite formulation.
For $d\in\NN$ let $\mathfrak S_d$ be the set of permutations of
$\{1,\ldots,d\}$. For $\sigma\in\mathfrak S_d$ we use the same formula
for $\op{S}_m^\sigma$ up to $m=d$.
For real trigonometric polynomials $p$ of mean zero and degree at most $d$ put
\[
 R(p)=\min_{\sigma\in\mathfrak S_d}\max_{1\le m\le d}
          \|\op{S}_m^\sigma p\|_\infty,\quad
 C_d=\sup_{p\ne0}\frac{R(p)}{\|p\|_\infty}.
\]
Inserting zero harmonics leaves $R(p)$ unchanged, so it is independent
of the degree bound $d$.
Sahakian observed that boundedness of $(C_d)$ would give a uniformly
convergent rearrangement for every continuous function. R\'ev\'esz
\cite[Section~4]{Revesz} proved the converse by dilation.
He restated the equivalence in \cite[Problem~19 and Proposition~20]{Revesz07}
and reported the bound $C_d=O(\sqrt{\log(d+1)})$.

Konyagin announced in 1989 \cite{Konyagin89} and proved in 1999
\cite{Konyagin99} that $C_d=O(\log\log(d+2))$. This yields uniform
convergence after rearrangement for $\omega(f,\delta)=o(1/\log\log(1/\delta))$
\cite[Theorems~1--3]{Konyagin07}.
For real $f$, the estimate $|\widehat f(j)|=O(j^{-1/2})$ also suffices
\cite[Theorem~4]{Konyagin}. For each $m\le d$, Konyagin
\cite[Theorem~3]{Konyagin} found a set $E_m$ of $m$ harmonics
whose sum has norm $O(\log\log\log(d+20))\|p\|_\infty$.
The sets $E_m$ must be nested to arise from one order.

\begin{theorem}\label{thm:restricted}
\outlineentry{2}{thm:restricted}{Theorem 1.2. Trigonometric polynomials}
Let $\mathcal A_d$ consist of the real trigonometric polynomials
of mean zero, uniform norm one and degree at most $d$ whose positive
frequencies are congruent to $1$ modulo $4$. Then
\[
 \lim_{d\to\infty}\max_{p\in\mathcal A_d}R(p)=\infty,\quad
 \lim_{d\to\infty} C_d=\infty .
\]
\end{theorem}

Hamm, Hayes and Petrosyan \cite[Section~III]{HHP19} express the problem
in terms of shifts. The correspondence between Fourier and Schur
multipliers studied by Neuwirth and Ricard
\cite[Equations~(1.1) and~(1.2)]{NR} identifies frequency selection
with diagonal selection in Toeplitz matrices.
In Section~\ref{sec:order} we associate to each partial sum a family
of circulants $W_z$ with positive column weights $\nu_z$. At each step
one normalized trace $p_z=N^{-1}\operatorname{tr}W_z$ increases.
For irrational $c\in(0,1)$ we take the first step at which
$\sum_{z:\,p_z>c}\nu_z\ge1/\sqrt2$.
The total weight tends to one and the largest weight tends to zero.
Thus the sum tends to $1/\sqrt2$. A uniform bound on the partial sums
would force this limit to be rational by
Propositions~\ref{thm:rigidity} and~\ref{prop:read}.

\section{Proofs}

Section~\ref{sec:reduction} reduces Theorems~\ref{thm:continuous}
and~\ref{thm:restricted} to Proposition~\ref{prop:finite}.
Sections~\ref{sec:rows} and~\ref{sec:order} construct a finite Fourier sum
and associate circulants to its partial sums. Under the uniform bound
\eqref{eq:assumption}, the estimates of Sections~\ref{sec:gram},
\ref{sec:profiles} and~\ref{sec:traces} imply that the normalized traces
approach a fixed compact subset of $\mathbb Q$ in weighted mean.
In Section~\ref{sec:cut} we apply the sampling lemma of
Section~\ref{sec:sampling} to these traces and obtain an irrational
limiting proportion, contrary to Proposition~\ref{thm:rigidity}
in Section~\ref{sec:phases}.

\subsection{Reduction to finite Fourier sums.}\label{sec:reduction}
We use normalized Haar measure on compact groups.
A character is a continuous homomorphism into $\mathbb S^1$.
For $s\in\NN$, $\lambda\in\ZZ^s$ and $x\in\RR^s$ write
$\langle\lambda,x\rangle=\sum_{j=1}^s\lambda_jx_j$.
For $x\in\TT^s$ take this sum modulo one.
Given a nonempty finite set $\Lambda\subset\ZZ^s$ and coefficients
$(a_\lambda)_{\lambda\in\Lambda}\in\CC^\Lambda$, put
\[
 F_E(x)=\sum_{\lambda\in E}a_\lambda\ephase{\langle\lambda,x\rangle},
 \quad E\subseteq\Lambda,\quad x\in\TT^s .
\]

\begin{proposition}\label{prop:finite}
\outlineentry{3}{prop:finite}{Proposition 2.1. Finite Fourier sums}
For each $K\ge1$ there is a finite Fourier sum $F_\Lambda$ in some
dimension $s$ such that every ordering of $\Lambda$ has an initial
segment $E$ satisfying
\[
 \|F_E\|_\infty>K\|F_\Lambda\|_\infty .
\]
\end{proposition}

\begin{proof}[Proof of Theorem~\ref{thm:restricted}]
\phantomsection\label{proof:restricted}
\outlineentry{3}{proof:restricted}{Proof of Theorem 1.2}
Fix $K\ge1$ and take $F_\Lambda$ in Proposition~\ref{prop:finite}
with $\|F_\Lambda\|_\infty=1$.
For $B=4k+1$, $k\in\NN$, put $b=4(1,B,\ldots,B^{s-1})$ and
$p_{E,B}(x)=\operatorname{Re}\big(\ephase{B^s x}F_E(bx)\big)$.
For large $B$ the frequencies $B^s+\langle\lambda,b\rangle$ are
positive, distinct and congruent to $1$ modulo $4$.
The image of Haar measure under $x\mapsto(B^sx,bx)$ converges weakly to
Haar measure on $\TT^{s+1}$, that is, against every continuous function.
For $a=(a_0,\ldots,a_s)\in\ZZ^{s+1}\setminus\{0\}$ the character
$\ephase{\langle a,\cdot\rangle}$ becomes an exponential of frequency
$a_0B^s+4\sum_{j=1}^s a_jB^{j-1}$. This polynomial in $B$ is nonzero
for all large $B$, so the exponential has integral zero.
Character sums are uniformly dense by Stone--Weierstrass.
For fixed $E$, every neighbourhood of a maximizer of
$|\operatorname{Re}(\ephase{t}F_E(y))|$ therefore meets the image
for all large $B$. Hence
\[
 \lim_{B\to\infty}\|p_{E,B}\|_\infty
 =\max_{(t,y)\in\TT\times\TT^s}|\operatorname{Re}(\ephase{t}F_E(y))|=\|F_E\|_\infty .
\]
For each ordering $\pi$ of $\Lambda$, let $E_m^\pi$ consist of its first $m$ indices.
The $\lambda$ with $a_\lambda\ne0$ label the nonzero harmonics of $p_{\Lambda,B}$.
Zero terms only repeat sums. There are finitely many orders and subsums, so
\[
 R(p_{\Lambda,B})=\min_\pi\max_m\|p_{E_m^\pi,B}\|_\infty
 \longrightarrow \min_\pi\max_m\|F_{E_m^\pi}\|_\infty>K .
\]
Here $1\le m\le|\Lambda|$. Since $\|p_{\Lambda,B}\|_\infty\le1$, for
large $B$ the polynomial $p=p_{\Lambda,B}/\|p_{\Lambda,B}\|_\infty$
satisfies $R(p)>K$ and belongs to $\mathcal A_d$ for all $d\ge\deg p$.
The maximum exists by continuity of $R$ and compactness of $\mathcal A_d$.
Since $C_d\ge\max_{p\in\mathcal A_d}R(p)$, we also have $C_d\to\infty$.
\end{proof}

\begin{proof}[Proof of Theorem~\ref{thm:continuous}]
\phantomsection\label{proof:continuous}
\outlineentry{3}{proof:continuous}{Proof of Theorem 1.1}
Given a permutation $\sigma$ of $\NN$, set
$\tau(1)=0$, $\tau(2j)=\sigma(j)$ and
$\tau(2j+1)=-\sigma(j)$ for $j\ge1$.
Then $U_{2m+1}^\tau f=\op{S}_m^\sigma f$. Consecutive sums differ by at most
$\|f\|_\infty$. It suffices to treat the sums $U_m^\tau f$.

Write $x_+=\max\{x,0\}$. For an open arc $I\subset\TT$ of length $|I|>0$,
$M\in\NN$ and $f\in C(\TT,\RR)$ put
\[
 d_{I,M}(f)=\inf_{\tau}\sup_{m\ge1}
 \big\|(|U_m^\tau f|-M)_+\big\|_{L^2(I,dx)} .
\]
The infimum runs over all bijections $\tau\colon\NN\to\ZZ$.
Orthogonality gives $\|U_m^\tau f\|_{L^2(\TT)}\le\|f\|_{L^2(\TT)}$.
Hence $d_{I,M}$ is finite. Since the modulus and positive part are
$1$-Lipschitz, the same estimate for $f-g$ gives
$|d_{I,M}(f)-d_{I,M}(g)|\le\|f-g\|_\infty$.

Given a real trigonometric polynomial $g$ and $\epsilon>0$, choose
$p\in\mathcal A_d$ by Theorem~\ref{thm:restricted} so that
\[
 \epsilon R(p)>2\left(M+\sum_{j\in\ZZ}|\widehat g(j)|\right).
\]
Fix a bijection $\tau\colon\NN\to\ZZ$. For $U=U_m^\tau p$ and
$E_m=\{\tau(1),\ldots,\tau(m)\}\cap\{1,\ldots,d\}$ we have
\[
 \operatorname{Re}\big(U(x)-\iu U(x+1/4)\big)
 =\sum_{j\in E_m}\op{A}_j(p,x).
\]
Indeed, $1-\iu\ephase{j/4}$ equals $2$ on the positive spectrum
of $p$ and zero on the negative spectrum. Since the $E_m$ induce
an order on the positive frequencies,
$2\max_{m\ge1}\|U_m^\tau p\|_\infty\ge R(p)$.

Choose an integer $b>1/|I|$ with $\widehat g(j)=0$ for $|j|\ge b$. Put
$F(x)=g(x)+\epsilon p(bx)$. The two spectra are disjoint.
Each order $\tau$ induces an order on the terms of $p(bx)$.
Each partial sum of the dilate has period $1/b$ and attains
its maximum modulus in $I$. Hence
\[
 \max_{m\ge1}\sup_{x\in I}|U_m^\tau F(x)|
 \ge\epsilon R(p)/2-\sum_{j\in\ZZ}|\widehat g(j)|>M .
\]
There are only finitely many orders of the nonzero terms of $F$.
For each order, continuity gives an $m$ with
$\|(|U_m^\tau F|-M)_+\|_{L^2(I)}>0$. Taking the minimum of these
positive norms gives $d_{I,M}(F)>0$. Since $\|F-g\|_\infty=\epsilon$
and real trigonometric polynomials are dense, the open set
$\{f:d_{I,M}(f)>0\}$ is dense in $C(\TT,\RR)$.

Intersect these sets over $M\in\NN$ and a countable base of arcs to
obtain $\mathcal R$. For each $f\in\mathcal R$, each $\tau$ and each $M\in\NN$, the open set
$\bigcup_{m\ge1}\{x\in\TT:|U_m^\tau f(x)|>M\}$ meets every basic arc. Both intersections, in $C(\TT,\RR)$ and in $\TT$,
are dense $G_\delta$ sets by Baire's theorem for complete metric spaces.

Let $h\in C(\TT,\RR)$ be Men'shov's function rescaled to period one.
For $g\in\mathcal R$ put
\[
 H(x)=h(2x)+2\cos(2\pi x)g(4x).
\]
Averaging the natural partial sum of $H$ of degree $n$ at $x$ and $x+1/2$
gives that of $h$ through degree $\lfloor n/2\rfloor$ at $2x$.
Thus no subsequence of the natural sums of $H$ converges everywhere.
The projection
\[
 (Pu)(x)=\tfrac14\sum_{j=0}^3\ephase{-j/4}u(x+j/4)
\]
retains precisely the frequencies $4k+1$, where
$\widehat H(4k+1)=\widehat g(k)$. In any order of the exponentials,
the projected sums therefore include every $\ephase{x}U_m^\tau g(4x)$
in the induced order $\tau$ of $\ZZ$. They are unbounded at some $x$,
so the original sums are unbounded at one of the four translates.
The bound on consecutive sums gives the assertion for paired orders.
\end{proof}

Suppose Proposition~\ref{prop:finite} fails. Then for some $K\ge1$ every
finite Fourier sum in every dimension admits an ordering
$\lambda_1,\ldots,\lambda_{|\Lambda|}$ such that
\begin{equation}\label{eq:assumption}
 \max_{1\le m\le|\Lambda|}\|F_{\{\lambda_1,\ldots,\lambda_m\}}\|_\infty
 \le K\|F_\Lambda\|_\infty .
\end{equation}

\subsection{Fourier coefficients indexed by rank-one matrices.}\label{sec:gram}

We use $\langle f,g\rangle=\int\bar f g\,d\mu$ in $L^2(\mu)$ and
unnormalized $\ell^p$ norms for vectors. For a matrix $M$ write
$M^{\mathsf T}$ for its transpose, $M^*$ for its adjoint and $\|M\|$
for its Euclidean operator norm. We denote the diagonal matrix with
diagonal $c$ by $\operatorname{diag}(c)$. The Frobenius inner product and norm are
$\langle M,N\rangle_{\mathrm F}=\operatorname{tr}(M^*N)$ and
$\|M\|_{\mathrm F}^2=\langle M,M\rangle_{\mathrm F}$.
We write $A\ll B$ or $B\gg A$ for $|A|\le CB$, with subscripts
indicating dependence of $C$. Write $\ind_A$ for the indicator of $A$
and $\mathbf1$ for the column vector of ones.
Identify $y\in\TT^n$ with $\zeta=(\ephase{y_j})_{j=1}^n$
and put $\zeta^a=\prod_{j=1}^n \zeta_j^{a_j}=\ephase{\langle a,y\rangle}$
for $a\in\ZZ^n$.

For a subgroup $\Lambda\subseteq\ZZ^n$, its annihilator $\Lambda^\perp$ satisfies
\[
 \Lambda^\perp=\{\zeta\in(\mathbb S^1)^n:\zeta^a=1\text{ for all }a\in\Lambda\},\quad
 \int_{\Lambda^\perp}\zeta^a\,d\zeta=\ind_\Lambda(a).
\]
Indeed, in an integer basis the Smith normal form gives generators
$d_i e_i$, $1\le i\le r$, $d_i>0$, of $\Lambda$. In the dual coordinates
$\zeta_i^{d_i}=1$ for $i\le r$, with the other coordinates free.
Integration in each coordinate gives the formula.

For $r\in\NN$ identify a symmetric matrix of order $r+1$ with the
vector of its $m_r=(r+1)(r+2)/2$ upper triangular entries in row order. For $z\in\ZZ^r$ put
\[
 v_z=\begin{pmatrix}1\\[7pt] z\end{pmatrix},\quad
 \lambda_z=v_zv_z^{\mathsf T},\quad
 \chi_z(y)=\ephase{\langle\lambda_z,y\rangle},\quad y\in\TT^{m_r} .
\]
The first row of $\lambda_z$ determines $z$. Thus the $\chi_z$ are orthonormal.

\begin{lemma}\label{lem:isolate}
Let $P(y)=\sum_{z\in\ZZ^r}b_z\chi_z(y)$ with finitely many nonzero
coefficients. If $[v_{z^1},\ldots,v_{z^\ell}]$ has rank $\ell$, then
$\sum_{j=1}^\ell|b_{z^j}|\le\|P\|_\infty$.
\end{lemma}

\begin{proof}
For $c\in\RR^\ell$ a left inverse of $V=[v_{z^1},\ldots,v_{z^\ell}]$ gives
\[
 \operatorname{rank}\Bigl(\sum_{j=1}^\ell c_j\lambda_{z^j}\Bigr)
 =\operatorname{rank}\bigl(V\operatorname{diag}(c)V^{\mathsf T}\bigr)
 =\#\{j:c_j\ne0\}.
\]
Thus the $\lambda_{z^j}$ are independent and, by the top left entry,
the only $\lambda_z$ in their span. For $H=(\sum_{j=1}^\ell\ZZ\lambda_{z^j})^\perp$
we obtain
\[
 \int_H P(y+h)\,dh=\sum_{j=1}^\ell b_{z^j}\chi_{z^j}(y).
\]
By linear independence, solve $\langle\lambda_{z^j},y\rangle=t_j$,
$1\le j\le\ell$, in $\RR^{m_r}$ with
$b_{z^j}\ephase{t_j}=|b_{z^j}|$. Reducing $y$ modulo one gives the bound.
\end{proof}

\begin{proposition}\label{prop:small}
Fix a nonempty finite set $S\subset\ZZ$ and $M\ge0$. For $r\in\NN$
and $b\in\CC^{S^r}$ put $P_b(y)=\sum_{z\in S^r}b_z\chi_z(y)$. Then
\[
 \lim_{\eta\downarrow0}
 \sup_{r\in\NN,\,b\in\CC^{S^r}:\,\|P_b\|_\infty\le M}
 \sum_{z\in S^r:\,|b_z|\le\eta}|b_z|^2=0 .
\]
\end{proposition}

\begin{proof}
Suppose the conclusion fails. Along a sequence $\eta\downarrow0$ choose
$r=r(\eta)$ and $b=b(\eta)$ with $\|P_b\|_\infty\le M$ so that,
for $b^\eta_z=b_z\ind_{\{|b_z|\le\eta\}}$, we have
$B=\|b^\eta\|_2^2\longrightarrow B_0>0$
after passing to a subsequence. This is possible since
$B\le\|b\|_2^2=\|P_b\|_2^2\le M^2$.
Discard finitely many terms so that $B>0$.
Fix an integer $p\ge2$ with $(p!)^{1/p}B_0>M^2$.
Let $X=[v_{z^1},\ldots,v_{z^p}]$ and $Y=[v_{w^1},\ldots,v_{w^p}]$
range over all ordered $p$-tuples of columns with $z^j,w^j\in S^r$,
allowing repetitions. The identity
\[
 \sum_{j=1}^p\lambda_{z^j}=XX^{\mathsf T}=YY^{\mathsf T}=\sum_{j=1}^p\lambda_{w^j}
\]
holds if and only if $Y=XO$ for some real orthogonal $O$.
Indeed, the correspondence between rows preserves inner products,
so it extends to an isometry of $\RR^p$. For each set of row pairs
arising from $X,Y$ with $XX^{\mathsf T}=YY^{\mathsf T}$ in any
dimension, choose one extension. Each set is a
subset of $(S^p\cup\{\mathbf1^{\mathsf T}\})^2$, so the resulting
list $\mathcal O$ is finite and depends only on $p,S$.

Since $\mathbf1^{\mathsf T}O=\mathbf1^{\mathsf T}$ and $O\mathbf1=\mathbf1$, every row with a
single nonzero entry is a coordinate vector. If $O$ is not a
permutation matrix, deleting these rows and the corresponding columns
leaves an orthogonal matrix $V$ of order $s\ge2$ with at least two
nonzero entries in each row and column.

Let $\mu=(\mu_i)_{i=1}^s$ and $\nu=(\nu_i)_{i=1}^s$ be families of
probability measures on $S$. Write $\mu_i(t)$ for the mass at $t$
and regard $x\in S^s$ as a row vector. For each such $V$ there is
an $\alpha\in(1/3,1/2)$ such that, for all $\mu,\nu$,
\begin{equation}\label{eq:affinity}
 \mathcal L_\alpha(\mu,\nu)=
 \sum_{x\in S^s:\,xV\in S^s}
 \prod_{i=1}^s\bigl(\mu_i(x_i)\nu_i((xV)_i)\bigr)^\alpha\le1 .
\end{equation}
Write $\bigotimes_{i=1}^s\mu_i$ for the product measure on $S^s$.
Cauchy--Schwarz gives $\mathcal L_{1/2}\le1$, with equality only if
$x\mapsto xV$ carries $\bigotimes_{i=1}^s\mu_i$ onto
$\bigotimes_{i=1}^s\nu_i$. In this case let
$\msupp\mu_i=\{t\in S:\mu_i(t)>0\}$ and
$u_i=\max\msupp\mu_i-\min\msupp\mu_i$.
Define $v_i$ similarly for $\nu_i$. On a Cartesian product the
width of a linear form is the sum of the coordinate widths weighted
by the absolute coefficients. With absolute values and inequalities
taken entrywise,
\[
 v=|V|^{\mathsf T}u,\quad u=|V|v,\quad
 |V|\mathbf1>\mathbf1,\quad |V|^{\mathsf T}\mathbf1>\mathbf1.
\]
If $u\ne0$, the first identity gives $\|v\|_1>\|u\|_1$ and the
second gives the reverse. Hence $u=v=0$, so equality requires two
atoms $x_0,y_0=x_0V$.

Near such a pair put
$\delta=\sum_{i=1}^s\big(2-\mu_i(x_{0,i})-\nu_i(y_{0,i})\big)$.
For $x\ne x_0$ at least three coordinates of $(x,xV)$ differ from
$(x_0,y_0)$. Changing one coordinate of $x$ changes at least two of
$xV$, and changing two or more changes $xV$ by invertibility.
The term at $x_0$ is at most $e^{-\alpha\delta}$ and every other term
is at most $\delta^{3\alpha}$. For $5/12\le\alpha\le1/2$ and
$\delta<(5/(24|S|^s))^4$, the bound $1-e^{-\alpha\delta}\ge5\delta/24$ gives
\[
 \mathcal L_\alpha(\mu,\nu)
 \le e^{-\alpha\delta}+|S|^s\delta^{3\alpha}
 \le 1-\tfrac5{24}\delta+|S|^s\delta^{5/4}\le1 .
\]
On the compact complement of these neighbourhoods in the product of
probability simplices, $\mathcal L_{1/2}<1$ uniformly. By continuity
and finiteness of $\mathcal O$ we may take the same $\alpha<1/2$
for all $V$.

The same $\alpha$ works for probability measures $\mu_i,\nu_i$ on
$S^r$. Writing $U_i$ for the $i$th column of $U$, we have
\[
 \sum_{U\in S^{r\times s}:\,UV\in S^{r\times s}}
 \prod_{i=1}^s\bigl(\mu_i(U_i)\nu_i((UV)_i)\bigr)^\alpha\le1 .
\]
For $r=1$ this is \eqref{eq:affinity}. For $r>1$ put
$\mu'_i(a)=\sum_{t\in S}\mu_i(a,t)$ for $a\in S^{r-1}$, and define
$\nu'_i$ similarly. Fix the first $r-1$ rows $A$ of $U$. Normalize the
slices $\mu_i(A_i,\cdot)$ and $\nu_i((AV)_i,\cdot)$ by their masses,
omitting terms of zero mass. Apply \eqref{eq:affinity} to the last row
and the induction hypothesis to the marginals $\mu'_i,\nu'_i$.

For $c=b$ and $c=b^\eta$, orthogonality gives
\[
 \langle P_{b^\eta}^p,P_c^p\rangle
 =\sum_{XX^{\mathsf T}=YY^{\mathsf T}}
    \prod_{j=1}^p\overline{b^\eta_{z^j}}c_{w^j}.
\]
Call a pair $(X,Y)$ a permutation pair if its column multisets
coincide. For a nonpermutation $O\in\mathcal O$, put
$\mu(z)=|b_z^\eta|^2/B$ and $\nu(z)=|c_z|^2/\|c\|_2^2$.
Each deleted row of $O$ pairs a column of $X$ with one of $Y$, giving
a factor $\sum_{z\in S^r}\sqrt{\mu(z)\nu(z)}\le1$ after normalization.
For the remaining $s$ columns use
\[
 \sqrt{\mu(z)\nu(w)}
 \le\|\mu\|_\infty^{1/2-\alpha}\big(\mu(z)\nu(w)\big)^\alpha
\]
and the preceding bound with $\mu_i=\mu$, $\nu_i=\nu$. Since
$B^{p/2}\|c\|_2^p\le M^{2p}$, we obtain
\[
 \sum_{Y=XO}\prod_{j=1}^p|b^\eta_{z^j}c_{w^j}|
 \le M^{2p}\|\mu\|_\infty^{s(1/2-\alpha)}=o(1),
 \quad\|\mu\|_\infty\le\eta^2/B .
\]
Every nonpermutation pair occurs in at least one of these finitely many sums,
so their total absolute contribution is $o(1)$. Permutation pairs
have weight $\prod_{j=1}^p|b^\eta_{z^j}|^2$ in both sums.
Counting $p!$ permutations per tuple overcounts only repeated indices.
The excess is at most
\[
 p!\binom p2 B^{p-2}\sum_{z\in S^r}|b^\eta_z|^4
 \le p!\binom p2\eta^2 B^{p-1}.
\]
Both inner products tend to $p!B_0^p$. By Cauchy--Schwarz,
\[
 p!B_0^p=\lim_{\eta\downarrow0}\frac{|\langle P_{b^\eta}^p,P_b^p\rangle|^2}
                       {\|P_{b^\eta}^p\|_2^2}
 \le M^{2p},
\]
contrary to the choice of $p$.
\end{proof}

\subsection{Rationality of limiting proportions for quadratic phases.}\label{sec:phases}

For integers $k\ge3$ and $L\ge1$ put $T=T_{k,L}=[-L,L]^k\cap\ZZ^k$.
Let $\Psi\in\ZZ^{r\times(k+1)}$ and let $\widetilde y\in\RR^{m_r}$
represent $y\in\TT^{m_r}$. Since $v_{\Psi v_t}$ is affine in $t\in\ZZ^k$,
\[
 \chi_{\Psi v_t}(y)=\ephase{Q_y(t)},\quad
 Q_y(t)=\langle\lambda_{\Psi v_t},\widetilde y\rangle,\quad \deg Q_y\le2 .
\]
For $f\colon T\to\CC$ define
\begin{equation}\label{eq:quad}
 \|f\|_{\mathrm{quad}}=\inf\left\{\sum_{j=1}^m|a_j|:
 f(t)=\sum_{j=1}^m a_j\ephase{Q_j(t)},\quad t\in T\right\}.
\end{equation}
Here $m\in\NN$, $a_j\in\CC$ and the $Q_j$ are real polynomials
of total degree at most two. We call $\ephase{Q_j}$ a quadratic phase.
The phases form a compact set since the coefficients of $Q_j$ can be
taken modulo one. Adding a constant to $Q_j$ allows multiplication by
any scalar of modulus one. The linear phases
$\ephase{\langle a,t\rangle/(2L+1)}$, $a\in T$, form a basis of $\CC^T$.
Thus \eqref{eq:quad} defines a norm whose unit ball is the convex hull
of all quadratic phases on $T$.

For a nonempty finite set $D$ write
\[
 \avg{D}{h}=\avg{x\in D}{h(x)}=\frac1{|D|}\sum_{x\in D}h(x),\quad
 \avg{t,u\in T}{h(t,u)}=\frac1{|T|^2}\sum_{(t,u)\in T^2}h(t,u).
\]
In this subsection we use normalized counting measure on boxes and
finite groups, so $\|h\|_2^2=\avg{D}{|h|^2}$. On each limit space
we use the specified probability measure.

\begin{proposition}\label{thm:rigidity}
\outlineentry{3}{thm:rigidity}{Proposition 2.4. Quadratic phases}
Let $R\subset[0,1]$ be compact and countable, and let $E$ be open
and closed in $R$. Suppose that for some $C<\infty$ and $\theta\in[0,1]$
the functions $f_{k,L}\colon T_{k,L}\to R$ satisfy
\[
 \sup_{k,L}\|f_{k,L}\|_{\mathrm{quad}}\le C,\quad
 \lim_{k\to\infty}\limsup_{L\to\infty}
 \left|\frac{|f_{k,L}^{-1}(E)|}{|T_{k,L}|}-\theta\right|=0 .
\]
Then $\theta\in\mathbb Q$.
\end{proposition}

\paragraph*{Limits of convex combinations.}
We first let $L\to\infty$ with $k$ fixed, then $k\to\infty$.
In both limits we equip the nonempty finite sets $D_n$ with normalized
counting measure. Suppose $u_n\colon D_n\to R$ and
$\|u_n-Bg_n\|_2=o(1)$ for some fixed $B>0$, where
\[
 g_n=\sum_{\ell=1}^{J_n}w_{n,\ell}\psi_{n,\ell},\quad
 \psi_{n,\ell}\colon D_n\to\mathbb S^1,\quad
 w_{n,\ell}\ge0,\quad\sum_{\ell=1}^{J_n}w_{n,\ell}=1 .
\]
Suppress $n$ in the weights, phases and residuals. For $r\in L^2(D_n)$,
\[
 \sum_{\ell=1}^{J_n}w_\ell\|r+\psi_\ell-g_n\|_2^2
 =\|r\|_2^2+1-\|g_n\|_2^2 .
\]
Starting with $r_0=0$, choose $\phi_{n,j}$ among the $\psi_\ell$
at each step so that
$r_j=r_{j-1}+\phi_{n,j}-g_n$ satisfies
$\|r_j\|_2^2\le\|r_{j-1}\|_2^2+1\le j$.

For a measurable map $F$ write $(F_*\mu)(A)=\mu(F^{-1}(A))$.
The support $\msupp\mu$ consists of the points at which every neighbourhood
has positive measure. Map $D_n$ into the product of $R$ and countably
many copies of $\mathbb S^1$ by $(u_n,\phi_{n,1},\phi_{n,2},\ldots)$.
We may adjoin countably many auxiliary $\mathbb S^1$-valued coordinates.
The product is compact and metrizable, so a subsequence of the image
measures converges weakly to a probability measure $\widetilde\mu$.
Write $u,\phi_j$ for the coordinate functions. Let $\pi$ omit $u$
and put $\mu=\pi_*\widetilde\mu$, $X=\msupp\mu$.

For fixed $m$ the residual bound gives
\[
 \left\|u_n-\frac Bm\sum_{j=1}^m\phi_{n,j}\right\|_2
 \le\|u_n-Bg_n\|_2+\frac Bm\|r_m\|_2
 \le\|u_n-Bg_n\|_2+\frac B{\sqrt m}.
\]
Passing to the limit in the integral of the squared modulus gives
\begin{equation}\label{ph:sample}
 \left\|u-\frac Bm\sum_{j=1}^m\phi_j\right\|_{L^2(\widetilde\mu)}
 \le\frac B{\sqrt m}.
\end{equation}
The isometry $h\mapsto h\circ\pi$ from $L^2(X,\mu)$ into
$L^2(\widetilde\mu)$ has closed range. By \eqref{ph:sample} this
range contains $u$. We identify $u$ with its preimage in $L^2(\mu)$,
where \eqref{ph:sample} still holds. Since $\ind_E$ is continuous on $R$,
along the chosen subsequence
$\mu(u^{-1}(E))=\lim_{n\to\infty}\big(|u_n^{-1}(E)|/|D_n|\big)$.

\begin{lemma}\label{ph:continuous}
If every weak $L^2(\mu)$ limit of a sequence of the $\phi_j$ has a
continuous representative, so does $u$.
\end{lemma}

\begin{proof}
The weak closure $W$ of the $\phi_j$ is compact and metrizable
in the unit ball of the separable Hilbert space $L^2(\mu)$.
Since $\msupp\mu=X$, each $\psi\in W$ has a unique continuous
representative. For an open ball $D$ about $x\in X$, the average
$\mu(D)^{-1}\int_D\psi\,d\mu$ is weakly continuous in $\psi$
and has modulus at most one on $W$. Shrinking $D$ to $x$ shows that
$\psi\mapsto\psi(x)$ is measurable and $|\psi(x)|\le1$.
Approximating $x$ by measurable maps of finite range gives joint
measurability of $(\psi,x)\mapsto\psi(x)$.

Let $\rho_m$ assign mass $1/m$ to each of $\phi_1,\ldots,\phi_m$,
counted with multiplicity. By compactness, some subsequence
$\rho_{m_\ell}$ converges weakly to a probability measure $\rho$ on $W$.
Dominated convergence gives continuity of
$v(x)=B\int_W\psi(x)\,d\rho(\psi)$. For every $h\in L^2(\mu)$,
\eqref{ph:sample} gives
\[
 \langle h,v\rangle=B\int_W\langle h,\psi\rangle\,d\rho(\psi)
 =\lim_{\ell\to\infty}\frac{B}{m_\ell}\sum_{j=1}^{m_\ell}\langle h,\phi_j\rangle
 =\langle h,u\rangle .
\]
Thus $v=u$ almost everywhere. Since $R$ is closed and $\msupp\mu=X$,
we have $v(X)\subseteq R$.
\end{proof}

Every nonzero weak $L^2(\mu)$ limit $\psi$ of the $\phi_j$ belongs
to their closed span, so $\langle\phi_i,\psi\rangle\ne0$ for some $i$.

If $u\colon X\to R$ is continuous and $R$ is partitioned into finitely
many relatively open and closed sets, finitely many coordinates determine
the piece containing $u(x)$. Indeed, for inverse images $A,B$ of two
distinct pieces, the open sets $\{(x,y):x_j\ne y_j\}$ cover the compact
set $A\times B$. Finite subcovers for all pairs give a coordinate
projection $Z$ separating the inverse images. Their images under $Z$
are disjoint compact sets, hence open and closed in $Z(X)$.

For $z\in\CC$ and a nonempty set $A\subseteq\CC$ write
$\mdist(z,A)=\inf_{a\in A}|z-a|$.

\begin{lemma}\label{ph:weyl}
Let $Q$ be a real polynomial on $\RR^k$ of total degree at most two.
If $|\avg{t\in T}{\ephase{Q(t)}}|\ge\delta>0$, then
\[
 Q(t)=P(t)+D(t/L),\quad \deg P,\deg D\le2 ,
\]
where $qP$ has integer coefficients for some $q\in\NN$.
Bounds for $q$ and the coefficients of $D$ depend only on $k,\delta$.
\end{lemma}

\begin{proof}
Write $Q(t)=t^{\mathsf T}At+b^{\mathsf T}t+c$, $A=A^{\mathsf T}$,
and put $n=2L+1$. All implied constants depend only on $k,\delta$.
For bounded $n$ it suffices to round the coefficients of $Q$ to integers.
Assume $n$ is large.

Fix $1\le j\le k$ and let $e_j$ be the $j$th coordinate vector.
Apply Cauchy--Schwarz in the other $k-1$ coordinates, expand the square
in $t_j$ and group the pairs by their difference $h\in\ZZ$. Since
$Q(t+he_j)-Q(t)=2ht^{\mathsf T}Ae_j+h^2A_{jj}+hb_j$,
\[
 \delta^2 n^{k+1}\le n^{1-k}\left|\sum_{t\in T}\ephase{Q(t)}\right|^2
 \le\sum_{|h|<n}\left|\sum_{t\in T\cap(T-he_j)}\ephase{2ht^{\mathsf T}Ae_j}\right|.
\]
Each inner sum factors into $k$ geometric sums of modulus at most $n$.
Let $H$ consist of the integers $h$ with $|h|<n$ for which every factor has
modulus at least $\delta^2 n/4$. The other terms contribute at most
$\delta^2 n^{k+1}/2$, so $|H|\ge\delta^2 n/2$. For $h\in H$ the
geometric sum formula and $4\mdist(x,\ZZ)\le|1-\ephase{x}|$ give
$2hAe_j=m_h+O(n^{-1})$ for some $m_h\in\ZZ^k$.
Let $d_j$ be the smallest gap in $H$. Then $d_j\le 2n/(|H|-1)\ll1$.
Subtracting the relations for two elements at this distance gives
$r_j=2d_jAe_j-m=O(n^{-1})$ for some $m\in\ZZ^k$.
For $h\in H$ we have $hr_j=d_jm_h-hm+O(n^{-1})$.
Since $hr_j$ is bounded, the integer vector $d_jm_h-hm$ takes only
$O(1)$ values. It is constant on some $H'\subseteq H$ with $|H'|\gg n$.
Subtracting at the two extremes of $H'$ gives
\[
 (\max H'-\min H')r_j=O(n^{-1}),\quad
 \max H'-\min H'\ge |H'|-1\gg n .
\]
Hence $r_j=O(n^{-2})$.

Put $q=2\prod_{j=1}^k d_j$. Then $qA=M+O(n^{-2})$ entrywise for an
integer matrix $M$. For every $j$, uniformly in $t\in T$,
\[
 Q(t+qe_j)-Q(t)=2qt^{\mathsf T}Ae_j+q^2A_{jj}+qb_j
 =qb_j+O(n^{-1})\pmod1 .
\]
The boxes $T$ and $T+qe_j$ differ in at most $2qn^{k-1}$ points.
Comparing their phase averages gives
\[
 \delta|1-\ephase{qb_j}|\le 2q/n+O(n^{-1}),\quad
 \mdist(qb_j,\ZZ)\ll n^{-1}.
\]
Round the coefficients of $qQ$ to the nearest integers to obtain $qP$.
The errors in degrees two, one and zero are $O(n^{-2})$, $O(n^{-1})$
and $O(1)$, respectively. Thus $D(x)=(Q-P)(Lx)$ has bounded coefficients.
\end{proof}

\paragraph*{Remark.}
Lemma~\ref{ph:weyl} also follows from a result of Green and Tao
for polynomials of arbitrary degree~\cite[Proposition~2.2]{GreenTao}. The proof above is independent
of their result.

For a subgroup $N$ of a finite abelian group $G$, the index
$[G:N]=|G/N|$ is the number of distinct cosets $x+N$.

\begin{lemma}\label{ph:bias}
Let $G$ be a finite abelian group and $\phi\colon G\to\mathbb S^1$.
Suppose that for every $h\in G$ there are $c_h\in\mathbb S^1$ and
a character $\chi_h$ of $G$ such that
\[
 \phi(x+h)\overline{\phi(x)}=c_h\chi_h(x),\quad x\in G .
\]
If $\avg{G}{\phi}\ne0$, then $\phi$ is constant on the cosets
of a subgroup of index $|\avg{G}{\phi}|^{-2}$.
\end{lemma}

\begin{proof}
Successive differences show that $h\mapsto\chi_h$ is a homomorphism.
For $h$ in its kernel $N$, averaging $\phi(x+h)=c_h\phi(x)$ gives
$c_h=1$. Hence $\phi$ is constant on the cosets of $N$ and
\[
 |\avg{G}{\phi}|^2
 =\avg{h\in G}{c_h\avg{x\in G}{\chi_h(x)}}
 =\frac{|N|}{|G|}.\qedhere
\]
\end{proof}

\begin{proof}[Proof of Proposition~\ref{thm:rigidity}]
\textit{First limit, $L\to\infty$ at fixed $k$.}
Choose a subsequence along which $|f_{k,L}^{-1}(E)|/|T_{k,L}|$
converges to some $\theta_k$. Apply the construction of \eqref{ph:sample}
with $D_L=T_{k,L}$, $B=C+1$, $u_L=f_{k,L}$ and $g_L=u_L/B$.
No auxiliary coordinates are needed. By \eqref{eq:quad}, $g_L$ is a convex
combination of quadratic phases.

Write $\phi_{L,j}(t)=\ephase{Q_{L,j}(t)}$. For each finitely supported
integer sequence $a=(a_j)_{j\ge1}$ put
\[
 \phi^a=\prod_{j\ge1}\phi_j^{a_j},\quad
 \phi_L^a=\prod_{j\ge1}\phi_{L,j}^{a_j},\quad
 Q_{L,a}=\sum_{j\ge1}a_j Q_{L,j}.
\]
The means $\avg{t\in T}{\phi_L^a(t)}$ converge to $\int_X\phi^a\,d\mu$.
If $\delta_a=|\int_X\phi^a\,d\mu|>0$, Lemma~\ref{ph:weyl} applies
to $Q_{L,a}$ with $\delta_a/2$ for all large $L$. On a subsequence,
\begin{equation}\label{ph:periodic}
 Q_{L,a}(t)=I_{L,a}(t)+P_a(t)+D_{L,a}(t/L),\quad D_{L,a}\to D_a .
\end{equation}
Here $I_{L,a}$ has integer coefficients, $P_a$ has rational coefficients
in $[0,1)$ and convergence is coefficientwise. The bounded denominators
leave finitely many choices for $P_a$. Since the set of $a$ is countable,
a diagonal extraction gives \eqref{ph:periodic} eventually for each $a$
with $\delta_a>0$.

For $\delta_a\ge\delta>0$ the bounds in Lemma~\ref{ph:weyl},
taken nonincreasing in the tolerance, leave only finitely many
$P_a$ and bound the coefficients of $D_a$ uniformly. For $P_a=P_b$ put
$c=2\pi\|D_a-D_b\|_\infty$, with the norm on $[-1,1]^k$. Since
\[
 |\phi_L^a(t)-\phi_L^b(t)|
 \le 2\pi\|D_{L,a}-D_{L,b}\|_\infty\longrightarrow c,\quad t\in T ,
\]
we have $\int(|\phi^a-\phi^b|-c)_+\,d\mu=0$. Full support gives
$\|\phi^a-\phi^b\|_{C(X)}\le c$. For each fixed rational part the $D_a$
with $\delta_a\ge\delta$ lie in a bounded subset of a finite-dimensional
space. Hence $\{\phi^a:\delta_a\ge\delta\}$ is relatively compact in $C(X)$.

If $\phi_{j_n}$ converges weakly to $\psi\ne0$, choose $i$ with
$|\langle\phi_i,\psi\rangle|=2\delta>0$. Then $\overline{\phi_i}\phi_{j_n}$
belongs to this family for all large $n$. Multiplying a uniformly
convergent subsequence by $\phi_i$ gives a continuous representative
of $\psi$. Lemma~\ref{ph:continuous} gives $u\in C(X,R)$.

Fix $\epsilon>0$ and choose an integer $m>(B/\epsilon)^2$.
Since $R$ is countable, cuts outside $R$ partition it into finitely
many relatively open and closed pieces of diameter $<\epsilon$.
Intersect these pieces with $E$ and $R\setminus E$ and omit empty sets.
Choose $s\ge m$ so that $Z=(\phi_1,\ldots,\phi_s)$ separates the inverse
images of the resulting pieces. Put $\nu=Z_*\mu$. Extend vectors in
$\ZZ^s$ by zeros when used as exponents of $\phi$ and set
\[
 \Gamma_1=\ZZ^s\cap\operatorname{span}_{\mathbb Q}
 \left\{a\in\ZZ^s:\int z^a\,d\nu(z)\ne0\right\}.
\]
For $n\in\NN$ and $a\in\ZZ^s$, if $na\in\Gamma_1$, then $a\in\Gamma_1$.
Thus every nonzero diagonal entry in the Smith normal form of $\Gamma_1$
is one. A basis $\alpha_1,\ldots,\alpha_d$ of $\Gamma_1$ extends to a
basis $\alpha_1,\ldots,\alpha_s$ of $\ZZ^s$.

For $1\le i\le d$ choose a finite $\mathcal F\subset\ZZ^s$ with
$\delta_a>0$ for $a\in\mathcal F$ and integers $n\ge1$, $c_a$ such that
\[
 n\alpha_i=\sum_{a\in\mathcal F}c_a a,\quad
 Q_{L,\alpha_i}=\frac1n\sum_{a\in\mathcal F}c_a Q_{L,a}.
\]
Pass to a subsequence on which the coefficients of
$\sum_{a\in\mathcal F}c_a I_{L,a}$ are fixed modulo $n$.
Division by $n$ then gives \eqref{ph:periodic} for $Q_{L,\alpha_i}$
with a fixed rational part modulo integer coefficients.
Repeat this for the $d$ basis vectors.

Take a common denominator $q$ of the $P_{\alpha_i}$, $1\le i\le d$,
with $q=1$ if $d=0$. Put $G=(\ZZ/q\ZZ)^k$ and $U(z)=(z^{\alpha_i})_{i=1}^s$.
The integer basis change makes $U$ a torus automorphism whose inverse
also has integer exponents. Since $qP_{\alpha_i}$ has integer coefficients,
$\ephase{P_{\alpha_i}(b)}$ is independent of the representative of $b\in G$.

Equip $G$ with normalized counting measure, $[-1,1]^k$ with $2^{-k}\,dx$
and $(\mathbb S^1)^{s-d}$ with normalized Haar measure.
Then $\nu$ is the image of their product under
\[
 F(b,x,w)=
 U^{-1}\left((\ephase{P_{\alpha_i}(b)+D_{\alpha_i}(x)})_{i=1}^d,w\right).
\]
Indeed, if $a\in\ZZ^s$ has $a_i\ne0$ for some $i>d$, then
$\sum_{i=1}^s a_i\alpha_i\notin\Gamma_1$. Thus $\int U(z)^a\,d\nu(z)=0$,
and integration in $w$ also gives zero. Each residue class modulo $q$
has limiting weight $1/|G|$. If $a_i=0$ for all $i>d$,
\eqref{ph:periodic} and Riemann sums in each class give
\[
 \int U(z)^a\,d\nu(z)=
 \frac{1}{2^k|G|}\sum_{b\in G}\int_{[-1,1]^k}
 \ephase{\sum_{i=1}^d a_i(P_{\alpha_i}(b)+D_{\alpha_i}(x))}\,dx .
\]
These moments determine the measure by density of trigonometric
polynomials. The product measure and $\mu$ have full support on their
compact domains, so the image of $F$ equals $\msupp\nu=Z(X)$.

On each $Z(u^{-1}(D))$ let $h$ take a fixed value in $D$.
Then $|u-h\circ Z|<\epsilon$. For fixed $b$ the image of $(x,w)$ under
$F$ is connected, so $h(F(b,x,w))$ is constant, say $v(b)$. Thus
\[
 \theta_k=\mu(u^{-1}(E))=\nu(h^{-1}(E))=\frac{|v^{-1}(E)|}{|G|}.
\]
Put $A(z)=(B/m)\sum_{j=1}^m z_j$ and let $g(b)$ be the average
of $A(F(b,x,w))$ over $x,w$. Cauchy--Schwarz in $x,w$ and
\eqref{ph:sample} give
\[
 \|v-g\|_2\le\|h-A\|_{L^2(\nu)}
 \le\|h\circ Z-u\|_{L^2(\mu)}+\frac B{\sqrt m}<2\epsilon .
\]
By the formula for $U^{-1}$, each coordinate of $F$ is a quadratic phase
in $b$ times a function of $x,w$ of modulus one. Hence $g$ is a sum
of quadratic phases with absolute coefficient sum at most $B$.
Each exponent $P$ is an integer combination of the $P_{\alpha_i}$, so
$qP$ has integer coefficients. For integer representatives of $a,b\in G$,
$P(b+a)-P(b)$ is affine in $b$. Its exponential is a constant times
a character of $G$.

\medskip\noindent\textit{Second limit, $k\to\infty$.}
Taking $\epsilon=1/k$ in the first limit gives $v_k,g_k$ on finite groups
$G_k$ of possibly unbounded order. We have
$\|v_k-g_k\|_2<2/k$ and
$|v_k^{-1}(E)|/|G_k|=\theta_k\longrightarrow\theta$
by the preceding estimates and the hypothesis on the proportions.
Apply the construction of \eqref{ph:sample} with $D_k=G_k$, $u_k=v_k$
and the convex combination $g_k/B$. Absorb the coefficient arguments
into the phases and split any unused mass equally between opposite
constant phases. Write $\phi_{k,j}$ for the selected phases on $G_k$
and $\mu,X,u,\phi_j$ for the new limit. The $\phi_{k,j}$ and all
characters satisfy the difference condition of Lemma~\ref{ph:bias}.
Products and conjugation preserve this condition.

\medskip\noindent\textit{Fourier expansions on the finite groups.}
Fix $i,j$ with $\delta_{ij}=|\langle\phi_i,\phi_j\rangle|>0$.
For all large $k$, Lemma~\ref{ph:bias} shows that
$q_{k,ij}=\overline{\phi_{k,i}}\phi_{k,j}$ is constant on the cosets
of a subgroup $N_{k,ij}$ with
\[
 [G_k:N_{k,ij}]=|\avg{G_k}{q_{k,ij}}|^{-2}
 \longrightarrow \delta_{ij}^{-2}.
\]
Since these indices are integers, they eventually equal
$m_{ij}=\delta_{ij}^{-2}$. The characters of $G_k/N_{k,ij}$ form an
orthonormal basis for normalized counting measure. Index them by
$I_{ij}=\{(i,j,\ell):1\le\ell\le m_{ij}\}$. Composing with the quotient
map gives characters $\chi_{k,\beta}$, $\beta\in I_{ij}$, on $G_k$.
For the finitely many earlier $k$ put $\chi_{k,\beta}=1$.

Adjoin the $\chi_{k,\beta}$ for all such pairs as coordinates.
Since there are countably many, the enlarged image measures have a
weakly convergent subsequence. Projection recovers the original measure,
preserving \eqref{ph:sample} and all $\delta_{ij}$. After omitting $u$,
denote the projected measure and its support again by $\mu$ and $X$.
Write $\chi_\beta$ for the added coordinate functions and regard
$u,\phi_j$ as functions on the enlarged space by composition with
the projection. Then
\[
 \langle\chi_\beta,\chi_{\beta^\prime}\rangle
 =\lim_{k\to\infty}\avg{G_k}{\overline{\chi_{k,\beta}}\chi_{k,\beta^\prime}}
 =\lim_{k\to\infty}\ind_{\{\chi_{k,\beta}=\chi_{k,\beta^\prime}\}}\in\{0,1\}.
\]
Inner product one implies equality on $X$ by full support. Identifying
equal coordinates gives a family $\mathcal B\subset C(X)$ orthonormal
in $L^2(\mu)$. For each fixed pair $i,j$ as above the $\chi_\beta$
with $\beta\in I_{ij}$ remain distinct. Parseval on $G_k/N_{k,ij}$
and joint convergence give
\[
 \sum_{\beta\in I_{ij}}|\langle\chi_\beta,\overline{\phi_i}\phi_j\rangle|^2
 =\lim_{k\to\infty}\sum_{\beta\in I_{ij}}
 \left|\avg{G_k}{\overline{\chi_{k,\beta}}q_{k,ij}}\right|^2=1 .
\]
Since $\|\overline{\phi_i}\phi_j\|_{L^2(\mu)}=1$, we have
$\overline{\phi_i}\phi_j\in\operatorname{span}\{\chi_\beta:\beta\in I_{ij}\}$.

\medskip\noindent\textit{Weak limits of the phases.}
Suppose $\phi_{j_n}$ converges weakly to $\psi\ne0$. Choose $i$ with
$\delta=|\langle\phi_i,\psi\rangle|>0$. Since $\delta_{i j_n}\to\delta$,
the integers $m_{i j_n}$ eventually equal $m=\delta^{-2}$.
Thus $\overline{\phi_i}\phi_{j_n}$ has at most $m$ nonzero coefficients
in $\mathcal B$ for all large $n$. Its weak limit
$\overline{\phi_i}\psi$ lies in the closed span of $\mathcal B$.
Any $m+1$ nonzero coefficients of the limit would remain nonzero
simultaneously for all large $n$. Hence $\overline{\phi_i}\psi$ is a
finite sum of continuous functions, and $\psi$ has a continuous
representative. Lemma~\ref{ph:continuous} and the convergence of the proportions give
$u\in C(X,R)$ and $\mu(u^{-1}(E))=\lim_{k\to\infty}\theta_k=\theta$.

\medskip\noindent\textit{Rationality of the limit.}
Choose a projection $Z$ onto $s$ coordinates among the $\phi_j,\chi_\beta$
separating $u^{-1}(E)$ and its complement. Let $Z_k$ be the corresponding
list of $\phi_{k,j},\chi_{k,\beta}$ on $G_k$. For $\nu=Z_*\mu$ on
$(\mathbb S^1)^s$ put
\[
 \delta_a=\left|\int z^a\,d\nu(z)\right|,\quad
 \Gamma_2=\operatorname{span}_{\ZZ}\{a\in\ZZ^s:\delta_a>0\}.
\]
Choose finitely many exponents $\alpha_1,\ldots,\alpha_d$ with
$\delta_{\alpha_i}>0$ that generate $\Gamma_2$ over $\ZZ$.
Indeed, each vector of a basis of $\Gamma_2$ is an integer combination
of finitely many such exponents. Since the means of $Z_k^{\alpha_i}$
have moduli tending to $\delta_{\alpha_i}>0$, Lemma~\ref{ph:bias} applies
for all large $k$. The respective indices eventually equal $\delta_{\alpha_i}^{-2}$.
The intersection $N_k$ of these subgroups has
$[G_k:N_k]\le\prod_{i=1}^d\delta_{\alpha_i}^{-2}$, with $N_k=G_k$
if $d=0$. Every $Z_k^a$ with $a\in\Gamma_2$ is constant
on the cosets of $N_k$. Pass to a subsequence with fixed index $m$ and
choose coset representatives $t_{k,j}$, $1\le j\le m$. On a further
subsequence $Z_k(t_{k,j})\to z^{(j)}$ for every $j$.

The $m$ cosets have equal mass. Since the moments outside $\Gamma_2$
vanish, we obtain
\[
 \int z^a\,d\nu(z)=\frac{\ind_{\Gamma_2}(a)}{m}
 \sum_{j=1}^m (z^{(j)})^a,\quad a\in\ZZ^s .
\]
Write $m_{zH}$ for the image of normalized Haar measure on $H$ under
$w\mapsto zw$. The integral of $w^a$ on $\Gamma_2^\perp$ is
$\ind_{\Gamma_2}(a)$. Equality of the moments gives
\[
 \nu=\frac1m\sum_{j=1}^m m_{z^{(j)}\Gamma_2^\perp}.
\]
If $d_1,\ldots,d_r$ are the positive diagonal entries in the Smith normal
form of $\Gamma_2$, then $\Gamma_2^\perp$ has $h=\prod_{i=1}^r d_i$
connected components, each of Haar mass $1/h$. The set $Z(u^{-1}(E))$
is open and closed in $Z(X)=\msupp\nu$. Its intersection with
$z^{(j)}\Gamma_2^\perp$ is therefore a union of $n_j$ components.
Counting cosets with multiplicity gives
\[
 \theta=\nu(Z(u^{-1}(E)))=\frac1{mh}\sum_{j=1}^m n_j\in\frac1{mh}\ZZ .
 \qedhere
\]
\end{proof}

\paragraph*{Remark.}
In Proposition~\ref{thm:rigidity} the compact set $R$ need not be countable.
In the first limit take $m>(B/\epsilon)^2$ and $Z=(\phi_1,\ldots,\phi_s)$,
$s\ge m$, separating $u^{-1}(E)$ from its complement. Construct
$\nu,G,F$ and $A(z)=(B/m)\sum_{j=1}^m z_j$ as above.
For $z\in Z(X)$ let $S(z)$ be the member of $\{E,R\setminus E\}$
containing $u(Z^{-1}(z))$. Since $S$ is locally constant, connectedness
gives $S(F(b,x,w))=S_b$ independent of $x,w$. Averaging over $x,w$ gives
\[
 \begin{aligned}
 \min_{x,w}\frac1{|G|}\sum_{b\in G}\mdist(A(F(b,x,w)),S_b)^2
 &\le\int_{Z(X)}\mdist(A(z),S(z))^2\,d\nu(z)\\[7pt]
 &\le\|A\circ Z-u\|_{L^2(\mu)}^2\le B^2/m .
 \end{aligned}
\]
Compactness gives a minimizing pair $(x,w)$. Fix this pair for all $b$.
Then $g(b)=A(F(b,x,w))$ has the same coefficient bound since $x,w$
contribute only factors of modulus one. Choose $v(b)\in S_b$ nearest
to $g(b)$. With $\epsilon=1/k$ the second limit applies, since
\[
 \|v-g\|_2\le\frac B{\sqrt m},\quad
 \frac{|v^{-1}(E)|}{|G|}=\nu\{z:S(z)=E\}=\theta_k .
\]

\subsection{Sampling along integer affine maps.}\label{sec:sampling}

\begin{lemma}\label{lem:sampling}
Fix $k\ge3$, $L\ge1$ and $T=T_{k,L}$. For each integer $D\ge D_0(k,L)$
there is a finite set $S=S(k,L,D)\subset\ZZ$ such that for every
integer $r>k$ there are a set $Z_r\subseteq S^r$ and a finitely
supported probability measure $\mu=\mu_r$ on $\ZZ^{r\times(k+1)}$ with the
following properties. For $\Psi\in\msupp\mu$ and $t\in T$ we have
$z_t=\Psi v_t\in S^r$. Define the probability measure $\nu=\nu_r$ on $S^r$ by
\[
 \nu(f)=\int\avg{t\in T}{f(z_t)}\,d\mu(\Psi)
       =\sum_{z\in S^r}\nu_z f(z),\quad f\colon S^r\to\CC .
\]
Here $\nu_z=\nu(\{z\})$. For a probability measure $\sigma$, write
$\sigma^{\otimes\ell}$ for the product of $\ell$ copies of $\sigma$.
Put $N=\lfloor D^{1.05r}\rfloor$. All limits in $r$ are taken with $k,L,D$ fixed.
\begin{enumerate}[label=\textup{(\roman*)}]
\item We have
\[
 \begin{gathered}
 \nu(Z_r)\to1,\quad \max_{z\in S^r}\nu_z\to0,\quad |S|^r\log N=o(N),\\[7pt]
 \min_{z\in Z_r}\frac{N\nu_z}{\log N}\to\infty,\quad
 \max_{z\in Z_r} N\nu_z\le N^{0.08}\quad\text{for all sufficiently large }r.
 \end{gathered}
\]
\item Outside a set of $\mu$-measure $o(1)$ the $z_t$ are distinct,
belong to $Z_r$ and satisfy
\begin{equation}\label{sa:isolate}
 \Big(\sum_{t\in T}\ZZ\lambda_{z_t}\Big)
 \cap\{\lambda_z:z\in Z_r\}=\{\lambda_{z_t}:t\in T\}.
\end{equation}
\item For each fixed $\ell\in\NN$,
\[
 \nu^{\otimes\ell}\big\{(z^1,\ldots,z^\ell):
 \operatorname{rank}[v_{z^1},\ldots,v_{z^\ell}]<\ell\big\}=o(1).
\]
\item There is a constant $\delta_{k,L,D}$ independent of $r$ and $f$
such that for every $r>k$ and $f\colon S^r\to[0,1]$,
\begin{equation}\label{sa:variance}
 \int\left|\avg{t\in T}{f(z_t)}-\nu(f)\right|^2\,d\mu(\Psi)
 \le\delta_{k,L,D},\quad
 \limsup_{L\to\infty}\limsup_{D\to\infty}\delta_{k,L,D}\ll k^{-1/2}.
\end{equation}
The implied constant is absolute.
\end{enumerate}
\end{lemma}

\begin{proof}
Put $d=k+1$, $m=r-k$ and $H=D\log D$. For $a=(a_0,\ldots,a_k)^{\mathsf T}\in\ZZ^d$ let $|a|$ denote its Euclidean norm.
On $|a|\le H$ take the probability measure
$\omega(a)=c_D\exp(-|a|^2/(2D^2))$,
where $c_D$ is chosen so that $\sum_{|a|\le H}\omega(a)=1$.
Choose the transposed rows of an $m\times d$ matrix $A$ with product
measure $\omega^{\otimes m}$. Let $\mu$ be the induced measure on $\Psi$, where
\[
 \Psi=\begin{pmatrix}0\quad I_k\\[7pt] A\end{pmatrix},\quad
 z_t=\binom{t}{Av_t},\quad
 S=\{i\in\ZZ:|i|\le H\sqrt{1+kL^2}\}.
\]
Since $|a\cdot v_t|\le H\sqrt{1+kL^2}$, we have $z_t\in S^r$.
Take $Z_r=\{z\in S^r:\nu_z\ge(2|S|)^{-r}\}$, so $\nu(Z_r^c)\le2^{-r}$.
Gaussian Riemann sums give $c_D\sim(2\pi)^{-d/2}D^{-d}$.
For fixed $a\cdot v_t$ the last $k$ coordinates determine $a_0$.
Summing their Gaussian weights bounds each level mass by
$c_D O_k(D^k)\le C_k/D$. Thus $\max_{z\in S^r}\nu_z\le(C_k/D)^m$.
Choose $D_0(k,L)$ so large that $2|S|=O_{k,L}(D\log D)<D^{1.05}$
and $C_kD^{-0.034}<1$. Then $N/(2|S|)^r$ grows exponentially and
\[
 N^{0.92}\max_{z\in S^r}\nu_z
 \le (D/C_k)^k(C_kD^{-0.034})^r\to0 .
\]
This proves (i).

The first $k$ coordinates distinguish the $z_t$. Samples with
$z_t\notin Z_r$ for some $t$ have mass at most $|T|2^{-r}$.
If $z\in Z_r$ and $\lambda_z=\sum_{t\in T}n_t\lambda_{z_t}$ with
$n_t\in\ZZ$, the first column gives
$\sum_{t\in T}n_t=1$ and $z=(u,Av_u)$, where $u=\sum_{t\in T}n_t t$.
Since $\nu_z>0$, the first $k$ coordinates of $z$ give $u\in T$.
Hence $z=z_u$, proving (ii).

For (iii), take $\ell$ independent copies of $\Psi$ and fix the $\ell$
parameters in $T$. In each of the last $m$ rows of $[z^1,\ldots,z^\ell]$,
every coordinate vector has mass at least $c=\omega(e_0)\omega(0)^{\ell-1}>0$.
Indeed, use the row $e_0=(1,0,\ldots,0)$ in one matrix and zero rows
in the others. The mass of samples missing any coordinate vector is
at most $\ell(1-c)^m$.

\paragraph*{The variance.}
Fix $t,u\in T$ and write $v=v_t$, $w=v_u$. Put
$P_{ij}=\omega\{a:a\cdot v=i,\ a\cdot w=j\}$ for $i,j\in S$.
The marginals are $p=P\mathbf1$ and $p'=P^{\mathsf T}\mathbf1$.
Omit zero rows and columns. Set
\[
 I=\{i:p_i>0\},\quad J=\{j:p'_j>0\},\quad
 M_{ij}=\frac{P_{ij}}{\sqrt{p_i p'_j}},\quad (i,j)\in I\times J.
\]
For $x\in\CC^I$, $y\in\CC^J$, Cauchy--Schwarz with weights $P_{ij}$
applied to $x_i/\sqrt{p_i}$ and $y_j/\sqrt{p'_j}$ gives
$|x^*My|\le\|x\|_2\|y\|_2$.
Taking square roots entrywise, we have $M\sqrt{p'}=\sqrt p$ and
$M^{\mathsf T}\sqrt p=\sqrt{p'}$. The largest singular value is
therefore one. Denote the second by $\kappa_{tu}$.

The $m$th Kronecker power of a matrix $B$ indexed by $I\times J$ has entries
$(B^{\otimes m})_{ab}=\prod_{\ell=1}^m B_{a_\ell b_\ell}$
for $a\in I^m$ and $b\in J^m$.
Thus $P^{\otimes m}$ is the joint mass matrix of $(Av,Aw)$.
Put $M_0=\sqrt p\,(\sqrt{p'})^{\mathsf T}$ and
\[
 X_a=f(t,a)\prod_{\ell=1}^m\sqrt{p_{a_\ell}},\quad
 Y_b=f(u,b)\prod_{\ell=1}^m\sqrt{p'_{b_\ell}} .
\]
Then $\|X\|_2,\|Y\|_2\le1$ and
\[
 \int f(z_t)f(z_u)\,d\mu-\int f(z_t)\,d\mu\int f(z_u)\,d\mu
 =X^*(M^{\otimes m}-M_0^{\otimes m})Y .
\]
Choose a singular value decomposition of $M$ with first pair
$\sqrt p,\sqrt{p'}$. Subtracting $M_0^{\otimes m}$ removes only the term
using this pair in every factor. The largest remaining singular value
is $\kappa_{tu}$ for every $m\ge1$.
Averaging over $(t,u)\in T^2$ gives
\[
 \int\left|\avg{t\in T}{f(z_t)}-\nu(f)\right|^2\,d\mu
 \le\avg{t,u\in T}{\kappa_{tu}}=:\delta_{k,L,D}.
\]

\paragraph*{Gaussian sums.}
Fix $k,L$ and let $D\to\infty$. Let $F$ be a fixed integer matrix with
$F\ZZ^d=\ZZ^s$, $s\in\{1,2\}$. The real solution of $Fa=b$ of minimum
norm is $y_b=F^{\mathsf T}(FF^{\mathsf T})^{-1}b$.
For $b\in\ZZ^s$ write
\begin{equation}\label{sa:lattice}
 \omega\{a:Fa=b\}=D^{-s}e^{-|y_b|^2/(2D^2)}c_{F,D}(b),\quad
 c_*=(2\pi)^{-s/2}(\det FF^{\mathsf T})^{-1/2}.
\end{equation}
Uniformly in $b$, $c_{F,D}(b)\le c_*+o(1)$, with
$c_{F,D}(b)=c_*+o(1)$ for $|y_b|\le H/2$.

For integer solutions, $a-y_b$ ranges over a translate of the
lattice $\ker F\cap\ZZ^d$ of rank $d-s$ in $\ker F$, orthogonal to $y_b$.
For $|y_b|\le H$ the cutoff has radius $(H^2-|y_b|^2)^{1/2}$. The uncut Gaussian sums
divided by $D^{d-s}$ have a common positive limit. In a lattice
basis these are Gaussian Riemann sums with mesh $1/D$ and arbitrary
shift. Convergence is uniform by uniform continuity on compact sets
and the bound $C e^{-c|x|^2}$ on the step functions, since the mesh
cells have bounded diameter. For $|y_b|\le H/2$ the scaled cutoff
tends uniformly to infinity.

This gives both estimates with a common constant $c$ in place of $c_*$.
By the same Gaussian tail bound, the sum of $D^{-s}e^{-|y_b|^2/(2D^2)}$
over $|y_b|>H/2$ is $o(1)$. Sum \eqref{sa:lattice} over $b\in\ZZ^s$
and let $D\to\infty$ to obtain
\[
 1=c\int_{\RR^s}\exp\left(-\frac{x^{\mathsf T}(FF^{\mathsf T})^{-1}x}{2}\right)\,dx
 =c/c_* .
\]
Whenever $c_{F,D}(b)>0$, we also have $c_{F,D}(b)\gg_F D^{s-d}$.
Indeed, the point of the translate nearest to zero has bounded norm
and survives the cutoff whenever the section is nonempty.

For $t,u\in T$ write
$\rho=\rho_{tu}=v^{\mathsf T}w/(|v||w|)$ and
$\gcd(t-u)=\gcd(t_1-u_1,\ldots,t_k-u_k)$, with $\gcd(0)=0$.
Suppose $|\rho|\le1/2$ and $\gcd(t-u)=1$. Then
$F\colon a\mapsto(a\cdot v,a\cdot w)$ maps $\ZZ^d$ onto $\ZZ^2$.
Solve for the difference by B\'ezout's identity, then for $a_0$.
Apply \eqref{sa:lattice} to $F$ and its two components.
Here $\det(FF^{\mathsf T})=|v|^2|w|^2(1-\rho^2)$. The three values
of $|y_b|^2/D^2$ are $Q,x^2,y^2$, respectively, where
\[
 \begin{gathered}
 h=(D|v|)^{-1},\quad h'=(D|w|)^{-1},\quad x=ih,\quad y=jh',\\[7pt]
 Q=\frac{x^2-2\rho xy+y^2}{1-\rho^2},\quad
 B=2Q-x^2-y^2\ge\frac{x^2+y^2}{3}.
 \end{gathered}
\]
Since $Q-x^2=(y-\rho x)^2/(1-\rho^2)$ and similarly for $y$,
we have $Q\ge\max\{x^2,y^2\}$. Thus for large $D$ every lattice
point with $Q\le(\log D)^2/4$ has $(i,j)\in I\times J$ and
\eqref{sa:lattice} gives uniformly
\[
 M_{ij}^2=\frac{hh'}{2\pi(1-\rho^2)}e^{-B/2}(1+o(1)).
\]
Since $x^2+y^2\le(1+|\rho|)Q$, we have $B\ge Q/2$.
For $Q>(\log D)^2/4$ the lower bounds on the positive marginals give
$M_{ij}^2\ll_{k,L}hh'D^{2d-2}e^{-(\log D)^2/16}$.
The sum over these indices is $o(1)$ since $|S|=O_{k,L}(D\log D)$.
The matrices of $Q$ and $B$ have eigenvalues
$(1\pm\rho)^{-1}$ and $(1\mp\rho)/(1\pm\rho)$, respectively.
Thus the matrix of $B$ has determinant one. The Riemann sum for
$\|M\|_{\mathrm F}^2=\sum_{i\in I,\,j\in J}M_{ij}^2$~gives
\begin{equation}\label{sa:integral}
 \kappa_{tu}^2\le\|M\|_{\mathrm F}^2-1\longrightarrow
 \frac{\int_{\RR^2} e^{-B/2}\,dx\,dy}{2\pi(1-\rho^2)}-1
 =\frac{\rho^2}{1-\rho^2}.
\end{equation}

For $\gcd(t-u)\ne1$ use $\kappa_{tu}\le1$.
For fixed $u$, counting residues bounds the fraction of such pairs by
\[
 \sum_{n=2}^{2L}\left(\frac1n+\frac1{2L+1}\right)^k
 \longrightarrow\sum_{n\ge2}n^{-k}\ll2^{-k},
\]
since the summands are bounded by $(2/n)^k$. Sign and permutation symmetry give
\[
 \begin{aligned}
 \avg{t,u\in T}{\rho_{tu}^2}
 &=\operatorname{tr}\left[\left(\avg{t\in T}{v_tv_t^{\mathsf T}/|v_t|^2}\right)^2\right]
 =\alpha^2+\frac{(1-\alpha)^2}{k},\\[7pt]
 \alpha&=\avg{t\in T}{|v_t|^{-2}}\le\avg{t\in T}{(1+t_1^2)^{-1}}\to0 .
 \end{aligned}
\]
For $\gcd(t-u)=1$ we have $\limsup_{D\to\infty}\kappa_{tu}\le2|\rho|$.
Indeed, \eqref{sa:integral} gives $2|\rho|/\sqrt3$ for $|\rho|\le1/2$,
and $\kappa_{tu}\le1$ suffices for $|\rho|>1/2$. For fixed $k,L$
the set $T^2$ is finite. We may therefore average the bounds for the
limit superior. Cauchy--Schwarz gives
\[
 \limsup_{L\to\infty}\limsup_{D\to\infty}\delta_{k,L,D}
 \le \frac2{\sqrt k}+\sum_{n\ge2}n^{-k}.\qedhere
\]
\end{proof}

\subsection{Approximation of a circulant by a sum of shifts.}\label{sec:profiles}

For $N\in\NN$ identify $G=\ZZ/N\ZZ$ with $\{0,\ldots,N-1\}$ under
addition modulo $N$. For $a\in\CC^G$, $H\in\CC^{G\times G}$ and
$\gamma,u\in G$ define the shift, the unitary Fourier matrix and the
normalized Frobenius norm by
\[
 (P_\gamma a)(u)=a(u-\gamma),\quad
 U=N^{-1/2}(\ephase{-hu/N})_{h,u\in G},\quad |H|_2=N^{-1/2}\|H\|_{\mathrm F}.
\]
Write $\delta_u$ for the coordinate vector at $u$. The discrete Fourier
transform of $a$ and the circulant with first column $a$ satisfy
\[
 \widehat a=\sqrt N\,Ua,\quad C(a)=[P_\gamma a]_{\gamma\in G}
 =U^*\operatorname{diag}(\widehat a)U .
\]

Let $\mathcal E=\{e_1,\ldots,e_b\}\subset G$ have $b\ge1$ elements.
Let $s=(s_i)_{i=1}^b\in\CC^b$ satisfy $|s_i|\le1$ and
$\|s\|_2^2\ge b/2$. Put $a=\sum_{i=1}^b s_i\delta_{e_i}$.
Fix $K\ge1$. Suppose $W$ is a Hermitian circulant with eigenvalues
in $[0,1]$ and $\beta=Wa$ satisfies $\|\beta\|_\infty\le K$.
Here $1\le i,j,\ell\le b$ and $u,\gamma\in G$. Set
\[
 x_\gamma=(\beta(\gamma+e_i))_{i=1}^b,\quad
 y_\gamma=(\beta(\gamma-e_i))_{i=1}^b,\quad
 c_\gamma=\frac{s^*x_\gamma}{\|s\|_2^2}.
\]
Since $\|x_\gamma\|_2\le\|\beta\|_2\le\|s\|_2$, we have $|c_\gamma|\le1$.
For $0<\lambda,\eta\le1$ put
\[
 \mathcal J_\lambda=\{0\}\cup\{\gamma:|c_\gamma|>\lambda/2\},\quad
 H_\lambda=\sum_{\gamma\in\mathcal J_\lambda}c_\gamma P_\gamma,\quad
 \mathcal T(\eta)=\frac1b\sum_{u\in G:\,|\beta(u)|\le\eta}|\beta(u)|^2 .
\]

\begin{lemma}
Suppose $n=0$ is the only solution in $\ZZ^b$ of
\begin{equation}\label{pr:diss}
 \sum_{i=1}^b n_i e_i=0,\quad\sum_{i=1}^b|n_i|\le8 .
\end{equation}
Then $|\mathcal J_\lambda|\le\lceil8/\lambda^2\rceil$ and
\begin{gather}
 d:=\frac1b\max_{\gamma\in G}\big(\|x_\gamma-c_\gamma s\|_2^2+
 \|y_\gamma\|_2^2\big)\ll_K \frac1{b\eta}+\sqrt{\mathcal T(\eta)},\label{pr:d}\\[7pt]
 \frac1b\|\beta-H_\lambda a\|_2^2
 \le \mathcal T(\lambda)+C_{K,\lambda}
 \left(\sqrt{\mathcal T(\eta)}+\frac d\eta+\frac1{\sqrt b}\right).\label{pr:cover}
\end{gather}
\end{lemma}

\begin{proof}
Since circulants commute, $C(\beta)C(a)^*=WC(a)C(a)^*$ is Hermitian.
Its first column satisfies
\begin{equation}\label{pr:identity}
 \sum_{\ell=1}^b\bar s_\ell\beta(u+e_\ell)=
 \sum_{\ell=1}^b s_\ell\overline{\beta(e_\ell-u)} .
\end{equation}
For fixed $\gamma\in G$ define
$X=x_\gamma s^*-s x_{-\gamma}^*$ and
$Y=y_\gamma s^*+\bar s\,y_\gamma^{\mathsf T}$.
For $i\ne j$ put $u=\gamma\pm e_i-e_j$ in \eqref{pr:identity}
and subtract the right side. With the plus sign, $\ell=j$ on the
left and $\ell=i$ on the right give $X_{ij}$. With the minus sign,
the terms $\ell=i,j$ on the left give $Y_{ij}$. The remaining arguments are
\[
 \gamma\pm e_i-e_j+e_\ell,\quad -\gamma\mp e_i+e_j+e_\ell .
\]
No opposite signs cancel in these triples. For fixed $\gamma$, sign
and side, two triples of equal value give a relation of length at most
six. By \eqref{pr:diss} the signed indices agree up to permutation.
Each value thus occurs at most six times.

Each entry of $X,Y$ has modulus at most $2K$. The diagonals contribute
$O_K(b)$ to the sum of moduli. For $|\beta|>\eta$ use
$|\beta|\le|\beta|^2/\eta$. For $|\beta|\le\eta$, Cauchy--Schwarz
gives at most $(b^3)^{1/2}(6b\mathcal T(\eta))^{1/2}$ per sign and side.
Hence
\[
 \|X\|_{\mathrm F}^2+\|Y\|_{\mathrm F}^2
 \ll_K \sum_{i,j=1}^b(|X_{ij}|+|Y_{ij}|)
 \ll_K b+\frac{\|\beta\|_2^2}{\eta}+b^2\sqrt{\mathcal T(\eta)} .
\]
For the projection onto $s^\perp$ and the squared norm of $Y$ we obtain
\[
 \left(I-\frac{ss^*}{\|s\|_2^2}\right)X=(x_\gamma-c_\gamma s)s^*,\quad
 \|Y\|_{\mathrm F}^2=2\|s\|_2^2\|y_\gamma\|_2^2+2|s^{\mathsf T}y_\gamma|^2 .
\]
Together with $\|\beta\|_2^2\le b$ and $\|s\|_2^2\ge b/2$, these identities give \eqref{pr:d}.

By \eqref{pr:diss} the nonzero differences $e_i-e_j$ are distinct.
Thus two distinct translates of $\mathcal E$ meet at most once.
Since $\|a\|_2^2(c_\gamma)_{\gamma\in G}=C(a)^*Wa=WC(a)^*a$,
\[
 \sum_{\gamma\in G} |c_\gamma|^2
 \le\frac{\|C(a)^*a\|_2^2}{\|a\|_2^4}
 =1+\frac{\sum_{1\le i,j\le b,\,i\ne j}|s_i s_j|^2}{\|s\|_2^4}<2 .
\]
Hence fewer than $8/\lambda^2$ shifts satisfy $|c_\gamma|>\lambda/2$.
Including zero gives $|\mathcal J_\lambda|\le q=\lceil8/\lambda^2\rceil$.
Put
\[
 \Omega=\{u:|\beta(u)|\ge\lambda\}\setminus
 \bigcup_{\gamma\in\mathcal J_\lambda}(\gamma+\mathcal E),\quad
 m=\max_{\gamma,\pm}|\Omega\cap(\gamma\pm\mathcal E)|.
\]
Then $|\Omega|\le b/\lambda^2$ and $m\le4bd/\lambda^2$.
Indeed, if $\gamma+e_i\in\Omega$ then $\gamma\notin\mathcal J_\lambda$,
so $|\beta(\gamma+e_i)-c_\gamma s_i|\ge\lambda/2$.
On $\Omega\cap(\gamma-\mathcal E)$ use $\|y_\gamma\|_2^2\le bd$.

For $\sigma=\pm1$ let $M_\sigma(u)$ count representations
$u=\sigma x+e_\ell-\sigma e_j$ with $x\in\Omega$,
requiring $\ell\ne j$ if $\sigma=1$.
Evaluate \eqref{pr:identity} at $x-e_j$ and isolate $\bar s_j\beta(x)$.
Sum over $x\in\Omega$ and $1\le j\le b$. Since
$\sum_{j=1}^b|s_j|\ge\|s\|_2^2\ge b/2$,
\[
 \frac{\lambda b}{2}|\Omega|\le\sum_{\sigma=\pm1}\sum_{u\in G}M_\sigma(u)|\beta(u)|.
\]
Fix $\sigma$ and write $M=M_\sigma$. Let $D(u)$ count ordered pairs
of representations of $u$ with disjoint index sets $\{\ell,j\}$ and
$\{\ell',j'\}$. Two representations give
\[
 \sigma(x-x')=e_{\ell'}-e_\ell+\sigma(e_j-e_{j'}).
\]
Cancel opposite occurrences of each $e_i$, keeping multiplicities.
If $x=x'$, all terms cancel by \eqref{pr:diss}.
For $\sigma=1$ this forces $(\ell',j')=(\ell,j)$ since $\ell\ne j$.
For $\sigma=-1$ the pair may also be reversed. In either case
the pairs share an index.

For fixed $x\ne x'$ the reduced coefficient vector is unique. Two distinct reductions
would give a nonzero relation of length at most eight in \eqref{pr:diss}.
At length four there are at most $(2!)^2$ assignments of the two indices
of each sign. At length two there are at most $b$ choices of the cancelled
index and $(2!)^2$ assignments per choice. Thus there are at most $4b$
assignments per ordered pair $x\ne x'$. Disjoint index sets force length
four, since $\ell\ne j$ for $\sigma=1$ and the signs within a representation
agree for $\sigma=-1$. Hence
\[
 \sum_{u\in G} M(u)^2\le2b^2|\Omega|+4b|\Omega|^2,\quad
 \sum_{u\in G} D(u)\le4|\Omega|^2 .
\]
For fixed $u$, prescribing either index restricts
$x=\sigma u-\sigma e_\ell+e_j$ to a translate of $\pm\mathcal E$,
and $x$ determines the other index. There are at most four choices of
a shared index in the first pair and its position in the second.
Thus at most $4m$ representations share an index with a given one,
so $M(u)^2\le4mM(u)+D(u)$ and $M(u)\le4m+\sqrt{D(u)}$.

Split at $|\beta|=\eta$. By Cauchy--Schwarz,
\[
 \begin{aligned}
 \sum_{u\in G} M(u)|\beta(u)|
 &\le\|M\|_2\sqrt{b\mathcal T(\eta)}
   +\frac{4m}{\eta}\|\beta\|_2^2+\|\beta\|_2\sqrt{\sum_{u\in G} D(u)}\\[7pt]
 &\ll_\lambda b^2\left(\sqrt{\mathcal T(\eta)}+\frac d\eta+\frac1{\sqrt b}\right).
 \end{aligned}
\]
Summing over the two signs and dividing by $\lambda b^2/2$ gives
\[
 \frac{|\Omega|}{b}\ll_\lambda
 \sqrt{\mathcal T(\eta)}+\frac d\eta+\frac1{\sqrt b}.
\]
Outside the selected translates the total squared error is at most
$b\mathcal T(\lambda)+K^2|\Omega|$. On points covered once it is at
most $qbd$ by \eqref{pr:d}. At most $\binom q2$ points are covered
more than once, with squared error at most $(K+q)^2$ each.
Dividing by $b$ proves \eqref{pr:cover}.
\end{proof}

\subsection{Rational limits of normalized traces.}\label{sec:traces}

For $t_h=h/N$, $0\le h<N$, consider
\begin{equation}\label{eq:mask}
 W=U^*\operatorname{diag}(m_h)U,\quad
 m_h\in\{0,t_h,1-t_h,1\},\quad
 p(W)=N^{-1}\operatorname{tr}W.
\end{equation}
Put $\mathcal C_K(N)=\{C(a):\|a\|_1\le K\}$ and
$\mdist_2(W,\mathcal C)=\inf_{H\in\mathcal C}|W-H|_2$.

\begin{lemma}\label{lem:mass}
For each $K\ge1$ there is a compact set
$\{0,1\}\subseteq R_K\subset[0,1]\cap\mathbb Q$ with the following
property. Let $N_j\to\infty$ and let $W_j$ satisfy \eqref{eq:mask}
in dimension $N_j$. If $\mdist_2(W_j,\mathcal C_K(N_j))\to0$, then
\begin{equation}\label{eq:mass}
 \lim_{j\to\infty}\mdist(p(W_j),R_K)=0 .
\end{equation}
\end{lemma}

\begin{proof}
Let $R_K$ be the set of all limits of $p(W)$ along sequences of
matrices satisfying \eqref{eq:mask} with $N\to\infty$ and
$\mdist_2(W,\mathcal C_K(N))\to0$. This set contains $0,1$ and is closed
by diagonal selection. Compactness of $[0,1]$ gives \eqref{eq:mass}.

Along a sequence realizing $p\in R_K$, choose $C(a_N)\in\mathcal C_K(N)$
with $|W-C(a_N)|_2=o(1)$. Enumerate $G$ as $\gamma_{1,N},\ldots,\gamma_{N,N}$
in order of nonincreasing $|d_{j,N}|$, where $d_{j,N}=a_N(-\gamma_{j,N})$.
The eigenvalues $H_N(h)$ of $C(a_N)$ satisfy
\[
 H_N(h)=\sum_{j=1}^N d_{j,N}\zeta_{j,N}(h),\quad
 \zeta_{j,N}(h)=\ephase{\gamma_{j,N}t_h},\quad
 \avg{h\in G}{|m_h-H_N(h)|^2}=o(1).
\]
Set $d_{j,N}=\gamma_{j,N}=0$ for $j>N$ and
$\zeta_N(h)=(\zeta_{j,N}(h))_{j\ge1}$. Pass to a subsequence on which
$d_{j,N}\to d_j$ for each $j$ and the images of normalized counting
measure under $h\mapsto(t_h,\zeta_N(h),m_h)$ converge weakly to a
probability measure $\sigma$ on $[0,1]\times(\mathbb S^1)^{\NN}\times[0,1]$.
Write $(t,z,u)$ for the coordinates. Since $\sum_{j\ge1}|d_{j,N}|\le K$,
we have
\[
 \sum_{j>q}|d_{j,N}|^2\le K|d_{q+1,N}|\le\frac{K^2}{q},\quad
 \left\|u-\sum_{j=1}^qd_j z_j\right\|_{L^2(\sigma)}
 \le\frac K{\sqrt q},\quad q\ge1 .
\]
The second estimate follows from the first by orthogonality and
passage to the limit. The constraint $u\in\{0,t,1-t,1\}$ is closed. Hence
\[
 u=F(z):=\sum_{j=1}^\infty d_jz_j\in\{0,t,1-t,1\}
 \quad\text{almost everywhere}.
\]
Since $\sum_{j\ge1}|d_j|\le K$, the series converges uniformly.
Thus $F$ is continuous and its mean is $p$.

The image of $\sigma$ under $(t,z,u)\mapsto(\ephase{t},z)$ is Haar
measure on a closed subgroup $H$. Indeed, for $k\in\ZZ$ and each
finitely supported integer sequence $a$,
\[
 \int \ephase{kt}z^a\,d\sigma
 =\lim_{N\to\infty}
 \ind_{\{k+\sum_{j\ge1}a_j\gamma_{j,N}\equiv0\bmod N\}}\in\{0,1\}.
\]
Let $H$ be the intersection of the kernels of the characters of mean one.
The image measure is supported on $H$. Every character of mean zero
is therefore nontrivial on $H$. The moments agree with those of Haar
measure and determine the measure by density of character sums.

Write $\pi(\ephase{t},z)=\ephase{t}$, $H_0=\ker(\pi|_H)$ and
$f(\ephase{t},z)=F(z)$. Since $t$ is uniform, $\pi(H)=\mathbb S^1$.
Put
$\mathcal J=\{(0,1/2),(1/2,1)\}$ and
$\mathcal B=\{t\mapsto0,\,t\mapsto t,\,t\mapsto1-t,\,t\mapsto1\}$.
On each $J\in\mathcal J$ the four branches $b\in\mathcal B$ are distinct.
By continuity and full support, for each $x\in H$ above $t\in J$ exactly
one branch satisfies $f(x)=b(t)$. Thus each indicator
$\ind_{\{f(x)=b(t)\}}$ is continuous there.

For $J\in\mathcal J$ and $b\in\mathcal B$ put
\[
 c_{J,b}(t)=\int_{H_0}\ind_{\{f(xw)=b(t)\}}\,dw,\quad
 \pi(x)=\ephase{t},\quad t\in J .
\]
The integral is continuous in $x$ and constant on cosets of $H_0$.
It is continuous in $t$ since the restriction of $\pi$ over the open
arc $\ephase{J}$ is a quotient map. For fixed $x$, uniform continuity makes
the subgroup of translations of $H_0$ preserving the integrand open.
By compactness it has finite index. Its cosets have equal measure
and the integrand is constant on each of them. Thus $c_{J,b}(t)$
is rational and hence constant on $J$. Haar invariance gives
\[
 p=\int_H\int_{H_0} f(xw)\,dw\,dx
 =\sum_{J\in\mathcal J}\sum_{b\in\mathcal B} c_{J,b}\int_J b(t)\,dt\in\mathbb Q .\qedhere
\]
\end{proof}

\subsection{A coefficient matrix for simultaneous tests of quadratic phases.}\label{sec:rows}

Fix $K\ge1$ and $k,L,D$ as in Lemma~\ref{lem:sampling}. Put $T=T_{k,L}$.
For $b,f\in\CC^T$ the norm $\|\cdot\|_*$ and its dual are given by
\[
 \|b\|_*=\sup_{\deg Q\le2}\left|\sum_{t\in T}b_t\ephase{Q(t)}\right|,\quad
 \|f\|_{\mathrm{quad}}=\sup_{\|b\|_*\le1}\left|\sum_{t\in T}b_t f(t)\right|.
\]
Here $Q$ ranges over real polynomials in $k$ variables of total degree
at most two. The second identity follows from the convex hull description
of the unit ball in \eqref{eq:quad}.
Taking $Q(t)=\langle t,y\rangle$ and integrating the squared modulus
over $y\in\TT^k$ gives $\sum_{t\in T}|b_t|^2\le\|b\|_*^2$.

By compactness, choose $b^1,\ldots,b^J$ in the unit ball of $\|\cdot\|_*$
so that every $b$ in the ball satisfies $\|b-b^i\|_1\le1$ for some $i$.
Put $\op{C}=(b_t^i)_{1\le i\le J,\,t\in T}$. Then $|b_t^i|\le1$ and
\begin{equation}\label{eq:test}
 \sup_{\deg Q\le2}\big\|\op{C}(\ephase{Q(t)})_{t\in T}\big\|_\infty\le1,\quad
 \|f\|_{\mathrm{quad}}\le\|\op{C}f\|_\infty+\|f\|_\infty .
\end{equation}
Replacing $b$ by $b^i$ in the duality formula costs at most
$\|b-b^i\|_1\|f\|_\infty\le\|f\|_\infty$.

Keep $K,k,L,D,\op{C}$ fixed as $r\to\infty$.
Take $S,\mu,\nu,N,Z_r$ from Lemma~\ref{lem:sampling} and set
$G=\ZZ/N\ZZ$. We construct a matrix $A=(s_{j,z})_{j\in G,\,z\in Z_r}$.

\paragraph*{Distribution of the rows.}
Choose the row labels independently with product measure $\xi$.
Retain the labels even when they give identical rows.
\begin{enumerate}[label=\textup{(\roman*)}]
\item Assign mass $\nu_z/2$ to each label $z\in Z_r$.
For this label prescribe the row $\sigma_j\delta_z^*$, where $\delta_z$
is the coordinate vector at $z$. Let $\mathcal M_z$ index these rows.
The signs $\sigma_j\in\{-1,1\}$ will be chosen after all labels are fixed.
\item For each $1\le i\le J$ assign mass $1/(8J|T|)$ to the test with
label $i$ and choose $\Psi$ according to $\mu$. If the $z_t=\Psi v_t$
are distinct, belong to $Z_r$ and satisfy \eqref{sa:isolate} as in
Lemma~\ref{lem:sampling}(ii), prescribe $b_t^i$ in column $z_t$ for each
$t\in T$, including zero entries.
Otherwise discard the test and use a zero row.
\end{enumerate}
Assign the remaining mass to zero rows and set all unspecified entries
to zero. Put $\chi(y)=(\chi_z(y))_{z\in Z_r}$. Since
$t\mapsto\chi_{z_t}(y)$ is a quadratic phase, \eqref{eq:test} gives
\begin{equation}\label{eq:testrow}
 \sup_{y\in\TT^{m_r}}\|A\chi(y)\|_\infty\le1 .
\end{equation}

Let $\mathcal I$ index the retained test rows. For $j\in\mathcal I$
write $(i_j,\Psi_j)$ for the labels and put $z_{j,t}=\Psi_j v_t$,
$t\in T$. The prescribed positions in column $z\in Z_r$, including
prescribed zeros, form the set
\[
 \mathcal E_z=\mathcal M_z\cup\{j\in\mathcal I:z=z_{j,t}\text{ for some }t\in T\}.
\]
Put $n_z=|\mathcal M_z|$ and $b_z=|\mathcal E_z|$. The mass of tests
prescribing column $z$ is at most
\[
 \frac1{8|T|}\sum_{t\in T}\mu\{\Psi:\Psi v_t=z\}=\frac{\nu_z}{8}.
\]
Thus $n_z$ and $b_z-n_z$ are binomial counts with respective means
$N\nu_z/2$ and at most $N\nu_z/8$. Outside a set of $\xi$-measure $o(1)$,
simultaneously for all $z\in Z_r$,
\begin{equation}\label{eq:counts}
 \frac{N\nu_z}{3}\le n_z\le\frac{2N\nu_z}{3},\quad
 b_z-n_z\le\frac{N\nu_z}{3}.
\end{equation}
For a binomial count $X$ of mean $m$,
$\int a^X\,d\xi\le\exp(m(a-1))$ for $a>0$.
Markov's inequality with $a=3/2$ and $a=2/3$ bounds the exceptional
mass by
$3\sum_{z\in Z_r}e^{-cN\nu_z}=o(1)$,
where $c=\tfrac23\log(3/2)-\tfrac14>0$.
The limit follows from Lemma~\ref{lem:sampling}(i).

Let $\mathcal D$ consist of the $z\in Z_r$ for which $\mathcal E_z$
admits a nonzero relation in \eqref{pr:diss}. By row symmetry,
conditional on $b_z$ alone, $\mathcal E_z$ is uniform among the subsets
of $G$ of size $b_z$. Label its elements uniformly. For each of the
$O(b_z^8)$ nonzero integer lists of length $b_z$ with $\ell^1$ norm at
most $8$, expose all positions in its support except one with coefficient
$n_i\ne0$. At most $\gcd(n_i,N)\le8$ of the remaining $N-7$ or more
positions give the relation. For $b_z\le N\nu_z\le N^{0.08}$ the
conditional exceptional mass is $O(b_z^8/N)=O(N^{-0.36})$. Hence
\[
 \sum_{z\in Z_r}\nu_z\,\xi\{z\in\mathcal D,\ b_z\le N\nu_z\}
 \ll N^{-0.36}.
\]
By \eqref{eq:counts} and Markov's inequality,
$\xi\{\nu(\mathcal D)>N^{-0.18}\}\le o(1)+O(N^{-0.18})=o(1)$.

\paragraph*{Uniform estimates for the tests.}
Let $H$ be a real function of the $N$ independent row labels.
If changing one label changes $H$ by at most $c>0$, McDiarmid's
bounded differences inequality \cite[Lemma~1.2]{McDiarmid} gives
\begin{equation}\label{eq:concentrate}
 \xi\left\{\left|H-\int H\,d\xi\right|>u\right\}
 \le2\exp\left(-\frac{2u^2}{Nc^2}\right),\quad u>0 .
\end{equation}
For $f\in[0,1]^{S^r}$ put
$f_\Psi=(f(z_t))_{t\in T}$ and
$V_i(f,\Psi)=(|(\op{C}f_\Psi)_i|-K)_+$ for $1\le i\le J$.
Outside a set of $\xi$-measure $o(1)$, uniformly in $f$,
\begin{equation}\label{eq:emp}
 \frac1N\sum_{j\in\mathcal I}V_{i_j}(f,\Psi_j)
 =\frac1{8J|T|}\int\sum_{i=1}^J V_i(f,\Psi)\,d\mu+o(1).
\end{equation}
The integral includes the tests discarded in \textup{(ii)}.
Each $V_i$ is bounded by $|T|$ and is $|T|$-Lipschitz in the uniform
norm. The discarded tests have mass $o(1)$, so the $\xi$-average of
the left side equals the right side with a uniform $o(1)$.
Apply \eqref{eq:concentrate} to the left side with $c=|T|/N$
on the grid $\{0,1/N,\ldots,1\}^{S^r}$. The grid has $e^{m_r'}$ points,
where $m_r'=|S|^r\log(N+1)=o(N)$ by Lemma~\ref{lem:sampling}(i).
For $u=|T|\sqrt{m_r'/N}$, the union bound gives exceptional mass at
most $2e^{-m_r'}$. Passing from the grid to the cube costs at most
$2|T|/N$.

\begin{lemma}\label{lem:collide}
Fix $\ell\in\NN$ and $\rho>0$. Outside a set of
$\xi$-measure $o(1)$ the following holds simultaneously for
all disjoint sets $G_1,\ldots,G_\ell\subseteq Z_r$ of
$\nu$-mass at least $\rho$ and all maps $z\mapsto\gamma_z\in G$
on $\bigcup_{i=1}^\ell G_i$ for which the sets
$\{\gamma_z:z\in G_i\}$ are pairwise disjoint.
At least $c_{\ell,\rho}N$ points $u\in G$, with $c_{\ell,\rho}>0$,
admit $z_i\in G_i$ such that
\[
 u-\gamma_{z_i}\in\mathcal M_{z_i},\quad 1\le i\le\ell,
 \quad \operatorname{rank}[v_{z_1},\ldots,v_{z_\ell}]=\ell .
\]
\end{lemma}

\begin{proof}
Fix the sets, shifts and $u$. Call $z$ a hit if $u-\gamma_z\in\mathcal M_z$.
The mass of choices with no hit in $G_i$ is
\[
 \prod_{\gamma\in G}\left(1-\tfrac12
 \sum_{z\in G_i:\,\gamma_z=\gamma}\nu_z\right)\le e^{-\rho/2}.
\]
Different sets use disjoint rows, so the mass of choices with a hit in
each set is at least $(1-e^{-\rho/2})^\ell$. For any tuple of hits
$z_i\in G_i$ the corresponding rows are distinct. Summing
$\prod_{i=1}^\ell(\nu_{z_i}/2)$ over tuples with
$\operatorname{rank}[v_{z_1},\ldots,v_{z_\ell}]<\ell$ gives $o(1)$
by Lemma~\ref{lem:sampling}(iii). Thus the number $H$ of admissible
points satisfies $\int H\,d\xi\ge cN$ for some $c=c(\ell,\rho)>0$.

Changing one row affects at most two points, its old and new translates.
Each column is unused or assigned a set and a shift. By
\eqref{eq:concentrate} the mass of choices for which $H<cN/2$ for
some assignment is at most
$2(1+N\ell)^{|Z_r|}\exp(-c^2N/8)=o(1)$,
since $|Z_r|\log N=o(N)$ by Lemma~\ref{lem:sampling}(i).
\end{proof}

\paragraph*{Small Fourier coefficients of the columns.}
Enumerate the pairs $(\ell,\rho)\in\NN\times\mathbb Q_{>0}$.
For each finite initial segment, Lemma~\ref{lem:collide},
\eqref{eq:counts}, \eqref{eq:emp} and $\nu(\mathcal D)\le N^{-0.18}$
hold together outside a set of $\xi$-measure $o(1)$. For each
sufficiently large $r$ choose rows satisfying these conditions for
an initial segment whose length tends to infinity.

For the columns $a_z$ of $A$ put
\[
 Y_r(\tau)=\frac1N\sum_{z\in Z_r}\nu_z
 \#\{h\in G:|\widehat a_z(h)|\le\tau\sqrt{n_z}\},\quad \tau>0 .
\]
We choose the signs in the rows indexed by $\mathcal M_z$, $z\in Z_r$,
so that
\begin{equation}\label{eq:smallball}
 \lim_{\tau\downarrow0}\limsup_{r\to\infty}Y_r(\tau)=0 .
\end{equation}

Give the sign choices normalized counting measure $\omega$. For fixed
$z\in Z_r$ and $h\in G$, $\widehat a_z(h)$ is the sum of $n_z$
independently signed terms of modulus one and a fixed contribution
from the tests. Apply the theorem of Erd\H{o}s \cite[Theorem~2]{Erdos}
to the open disk centred at the negative of this contribution with
radius $q=\lfloor\tau\sqrt{n_z}\rfloor+1$. Uniformly in $z,h$,
$$
 \omega\{|\widehat a_z(h)|\le\tau\sqrt{n_z}\}
 \ll\frac{q}{\sqrt{n_z}}\le\tau+n_z^{-1/2}.
$$
Put $h_r=(\min_{z\in Z_r}n_z)^{-1/2}$. By \eqref{eq:counts} and
Lemma~\ref{lem:sampling}(i), $h_r\to0$. Averaging over $h$ and summing
with weights $\nu_z$ gives
\[
 \int Y_r(\tau)\,d\omega\ll\tau+h_r,\quad
 \int\!\int_{h_r}^1Y_r(t)t^{-3/2}\,dt\,d\omega\ll1 .
\]
Choose signs for which the inner integral is bounded by the same
constant. By monotonicity of $Y_r$, integration over $[\tau,2\tau]$
gives $Y_r(\tau)\ll\sqrt\tau$ for $h_r\le\tau\le1/2$.
This proves \eqref{eq:smallball}.

\subsection{Circulants associated with the Fourier partial sums.}\label{sec:order}

For $\ell\in\ZZ$ put $w_\ell=(1-|\ell|/N)_+$. The Fej\'er kernel satisfies
\[
 \mathcal F_N(x)=\sum_{|\ell|<N}w_\ell\ephase{\ell x}
 =\frac1N\left|\sum_{j=0}^{N-1}\ephase{jx}\right|^2,\quad
 \frac1N\sum_{j=0}^{N-1}\mathcal F_N(x-j/N)=1 .
\]
Extend $\widehat a_z$ periodically to $\ZZ$ with period $N$.
For $(x,y)\in\TT\times\TT^{m_r}$ put
\begin{align*}
 F(x,y)&=\frac1N\sum_{j=0}^{N-1}\mathcal F_N(x-j/N)(A\chi(y))_j\\[7pt]
       &=\frac1N\sum_{z\in Z_r}\sum_{|\ell|<N}
          w_\ell\widehat a_z(\ell)\ephase{\ell x}\chi_z(y).
\end{align*}
Positivity of $\mathcal F_N$ and \eqref{eq:testrow} give $\|F\|_\infty\le1$.
The frequencies in $\Lambda=\{(\ell,\lambda_z):\ell\in\ZZ,\ |\ell|<N,\ z\in Z_r\}$
are distinct. By \eqref{eq:assumption} choose an order of $\Lambda$ for which
every partial sum $F_m$ satisfies $\|F_m\|_\infty\le K$.
Include the terms with zero coefficients and put $F_0=0$.
At step $m$, $0\le m\le|\Lambda|$, let $\varepsilon_{\ell,z}$
indicate membership in the first $m$ terms.

We index the Toeplitz diagonals by $i-j$ and put
$T_z=(\varepsilon_{i-j,z})_{0\le i,j<N}$. Entrywise multiplication
$\circ$ by $T_z$ selects diagonals as in the work of the second author
with Hladnik and Holbrook \cite{HHS}. Let $\mathcal P$ denote the
orthogonal projection onto the circulants in the Frobenius inner product.
For $v\in\CC^N$ the circulant projection formula of Chan
\cite[p.~768]{Chan}, in the form recorded by the second author
in \cite[Equation~(18)]{Serra07}, gives
\[
 \mathcal P(T_z\circ C(v))=C(m_z\circ v),\quad
 m_z(h)=\left(1-\frac hN\right)\varepsilon_{h,z}
       +\frac hN\varepsilon_{h-N,z},
\]
where $0\le h<N$ and $\varepsilon_{-N,z}=0$. Indeed, projection
averages $N-h$ copies of $\varepsilon_{h,z}v_h$ and $h$ copies of
$\varepsilon_{h-N,z}v_h$ on the cyclic diagonal $i-j\equiv h\pmod N$.

For $z\in Z_r$ take $v=\widehat a_z/N$ and put $u_\ell=U^*\delta_{\ell\bmod N}$.
Since $u_{-j}u_{-j}^*$ is circulant, projection preserves the quadratic
form at $u_{-j}=U\delta_j$. The corresponding eigenvalue of
$\mathcal P(T_z\circ C(v))$ is the Fej\'er mean of the Toeplitz coefficients
\cite[Equation~(17) and Proposition~4.3(4)]{Serra07}. For $j\in G$,
\[
 \begin{aligned}
 u_{-j}^*(T_z\circ C(v))u_{-j}
 &=\sum_{h=0}^{N-1}m_z(h)v_h\ephase{jh/N}\\[7pt]
 &=\frac1N\sum_{|\ell|<N}\varepsilon_{\ell,z}w_\ell\widehat a_z(\ell)\ephase{\ell j/N}
 =\big(U^*\operatorname{diag}(m_z)Ua_z\big)_j .
 \end{aligned}
\]
Taking $v=\mathbf1$ gives $\mathcal P T_z=C(m_z)$.
We use its first column $m_z$ as the eigenvalue vector of
\[
 W_z=U^*\operatorname{diag}(m_z)U
 =\sum_{|\ell|<N}\varepsilon_{\ell,z}w_\ell u_\ell u_\ell^* .
\]
Each $W_z$ satisfies \eqref{eq:mask}. Adding $(\ell,\lambda_z)$ increases
$W_z$ by $w_\ell u_\ell u_\ell^*$ and leaves the other matrices unchanged.
Since $w_h+w_{h-N}=1$ for $0\le h<N$, each $W_z$ increases from $0$ to $I$.
At a fixed step put
\[
 p_z=\frac1N\operatorname{tr}W_z=(W_z)_{jj},\quad
 p=(p_z)_{z\in Z_r},\quad \beta_z=W_za_z,\quad B=[\beta_z]_{z\in Z_r}.
\]
The diagonal entry is independent of $j\in G$. Summing the Fej\'er
means with weights $\chi_z(y)$ gives
\begin{equation}\label{eq:rowbound}
 (F_m(j/N,y))_{j=0}^{N-1}=B\chi(y),\quad
 \sup_{y\in\TT^{m_r}}\|B\chi(y)\|_\infty\le K .
\end{equation}

\paragraph*{Approximation on the prescribed positions.}
Keep $K,k,L,D,\op{C}$ fixed. For each sufficiently large $r$ choose
any step $m=m(r)$ satisfying \eqref{eq:rowbound}. In each column $z$
use the notation of Section~\ref{sec:profiles} with subscript $z$,
set $\mathcal E_z$ and vector $s_z=(s_{j,z})_{j\in\mathcal E_z}$.
In particular,
\[
 x_{\gamma,z}=(\beta_z(\gamma+j))_{j\in\mathcal E_z},\quad
 c_{\gamma,z}=\frac{s_z^*x_{\gamma,z}}{\|s_z\|_2^2},\quad \gamma\in G .
\]
For $h=(h_z)_{z\in Z_r}$ put
$\langle h\rangle_\nu=\sum_{z\in Z_r}\nu_z h_z$.
Write $\mathcal T(\eta)=(\mathcal T_z(\eta))_{z\in Z_r}$ and
$d=(d_z)_{z\in Z_r}$.
The total weight is $\nu(Z_r)$. By \eqref{eq:counts},
$\|a_z\|_2^2\ge n_z\ge b_z/2$ and $\nu_z/b_z\le3/N$.
Orthogonality in \eqref{eq:rowbound} gives $|\beta_z(u)|\le K$
for $z\in Z_r$ and $u\in G$. Extend each row of $B$ by zero to $S^r$.
By Proposition~\ref{prop:small},
\[
 \langle\mathcal T(\eta)\rangle_\nu\le
 \frac3N\sum_{u\in G}\sum_{z\in Z_r:\,|\beta_z(u)|\le\eta}|\beta_z(u)|^2,
 \quad \lim_{\eta\downarrow0}\limsup_{r\to\infty}
 \langle\mathcal T(\eta)\rangle_\nu=0.
\]
On $\mathcal D$ set $H_{\lambda,z}=0$ and keep the definition of $d_z$
in \eqref{pr:d}. Both squared norms are at most $\|\beta_z\|_2^2\le b_z$,
so $d_z\le2$. Average \eqref{pr:d} off $\mathcal D$.
Since $\nu(\mathcal D)=o(1)$ and $\min_{z\in Z_r} b_z\to\infty$,
Cauchy--Schwarz gives
\[
 \limsup_{r\to\infty}\langle d\rangle_\nu
 \ll_K \left(\limsup_{r\to\infty}\langle\mathcal T(\eta)\rangle_\nu\right)^{1/2}.
\]
Letting $\eta\downarrow0$ yields $\langle d\rangle_\nu=o(1)$.

For fixed $\lambda,\eta$ average \eqref{pr:cover} off $\mathcal D$,
using $\langle d\rangle_\nu/\eta=o(1)$. The contribution from $\mathcal D$
is $o(1)$ since $\|\beta_z\|_2^2/b_z\le1$. Taking the limit superior
in $r$ and then letting $\eta\downarrow0$ gives
\[
 \limsup_{r\to\infty}
 \left\langle b_z^{-1}\|(W_z-H_{\lambda,z})a_z\|_2^2\right\rangle_\nu
 \le\limsup_{r\to\infty}\langle\mathcal T(\lambda)\rangle_\nu .
\]
Letting $\lambda\downarrow0$ gives
\begin{equation}\label{eq:recovery}
 \lim_{\lambda\downarrow0}\limsup_{r\to\infty}
 \left\langle b_z^{-1}\|(W_z-H_{\lambda,z})a_z\|_2^2\right\rangle_\nu=0 .
\end{equation}

\begin{lemma}\label{lem:ellone}
Fix $0<\lambda\le1$ and $\epsilon>0$. Outside a subset of $Z_r$
of $\nu$-mass $o(1)$,
\[
 \sum_{\gamma\in\mathcal J_{\lambda,z}}|c_{\gamma,z}|\le K+\epsilon .
\]
\end{lemma}

\begin{proof}
Suppose the exceptional mass stays bounded away from zero along a
subsequence. Discard $\mathcal D$, of mass $o(1)$. Each list of moduli
has length at most $q=\lceil8/\lambda^2\rceil$. Sort each list and
round down to multiples of $\epsilon/(2q)$. The loss is at most
$\epsilon/2$. Since $|c_{\gamma,z}|\le1$, only finitely many rounded
lists occur. On a further subsequence some list $\xi_1,\ldots,\xi_\ell$
occurs on sets of mass bounded away from zero. The corresponding
shifts $\gamma_{z,i}$ are distinct for each $z$ and satisfy
$|c_{\gamma_{z,i},z}|\ge\xi_i$ for $1\le i\le\ell$, with
$\sum_{i=1}^\ell\xi_i>K+\epsilon/2$.

For fixed $z$, a fraction $\ell^{-\ell}$ of the maps
$\kappa\colon G\to\{1,\ldots,\ell\}$ satisfy $\kappa(\gamma_{z,i})=i$
for every $i$. By averaging, some map retains at least this fraction
of the mass. Fix a rational $\rho>0$ such that the retained mass is
at least $2\ell\rho$. Since $\max_{z\in Z_r}\nu_z=o(1)$, we can choose
disjoint sets $G_1,\ldots,G_\ell$ of retained columns, each of mass
in $[\rho,2\rho]$. For $z\in G_i$ put $\gamma_z=\gamma_{z,i}$.
The sets of shifts are pairwise disjoint because $\kappa(\gamma_z)=i$.

By \eqref{eq:counts}, $b_z\le N\nu_z$. Hence
\[
 \sum_{i=1}^\ell\sum_{z\in G_i}\sum_{j\in\mathcal M_z}
 |\beta_z(j+\gamma_z)-c_{\gamma_z,z}s_{j,z}|^2
 \le N\langle d\rangle_\nu=o(N).
\]
Only $o(N)$ indices $u=j+\gamma_z$ have an error above $\epsilon/(4\ell)$.
By Lemma~\ref{lem:collide} some remaining $u$ admits columns $z_i\in G_i$
with linearly independent $v_{z_i}$ and $u-\gamma_{z_i}\in\mathcal M_{z_i}$.
The corresponding entries of $A$ have modulus one. Hence
Lemma~\ref{lem:isolate} and \eqref{eq:rowbound} give
\[
 K\ge\sum_{i=1}^\ell|\beta_{z_i}(u)|\ge\sum_{i=1}^\ell\xi_i-\epsilon/4>K .
 \qedhere
\]
\end{proof}

\begin{proposition}\label{prop:read}
Put $\Pi=\operatorname{diag}(p_z)_{z\in Z_r}$ and
$\Omega=\{(j,z_{j,t}):j\in\mathcal I,\ t\in T\}$, including prescribed zeros.
Let $\mathcal P_\Omega$ set entries outside $\Omega$ to zero.
For every sequence of steps satisfying \eqref{eq:rowbound},
\begin{align}
 \sum_{z\in Z_r}\nu_z\mdist(p_z,R_K)&=o(1),\label{eq:rat}\\[7pt]
 \|\mathcal P_\Omega(B-A\Pi)\|_{\mathrm F}^2&=o(N).\label{eq:read}
\end{align}
\end{proposition}

\begin{proof}
Fix $0<\lambda,\epsilon\le1$ and put
$\Delta_z=\mdist_2(W_z,\mathcal C_K(N))+|p_z-c_{0,z}|\le3$.
Exclude $\mathcal D$ and the exceptional set of Lemma~\ref{lem:ellone},
of total $\nu$-mass $o(1)$. For the remaining columns write $H=H_{\lambda,z}$.
Each $P_\gamma$ is unitary and $P_\gamma\delta_0=\delta_\gamma$, so
Lemma~\ref{lem:ellone} gives
\[
 \|H\|\le\|H\delta_0\|_1=\sum_{\gamma\in\mathcal J_{\lambda,z}}|c_{\gamma,z}|
 \le K+\epsilon,\quad
 \left\|\frac{K}{K+\epsilon}H\delta_0\right\|_1\le K .
\]
Thus $KH/(K+\epsilon)=C(KH\delta_0/(K+\epsilon))\in\mathcal C_K(N)$.
Only $P_0$ has nonzero trace among the shifts, and $0\in\mathcal J_{\lambda,z}$.
Using $|H|_2\le\|H\|\le K+\epsilon$, we obtain
\[
 \begin{aligned}
 |p_z-c_{0,z}|
 &=\frac1N|\operatorname{tr}(W_z-H)|\le |W_z-H|_2,\\[7pt]
 \mdist_2(W_z,\mathcal C_K(N))
 &\le |W_z-H|_2+\frac{\epsilon}{K+\epsilon}|H|_2
 \le |W_z-H|_2+\epsilon .
 \end{aligned}
\]
Hence $\Delta_z\le2|W_z-H|_2+\epsilon$.

Let $\rho_h$, $h\in G$, be the eigenvalues of $W_z-H$ in the Fourier
basis. Since $Ua_z=\widehat a_z/\sqrt N$,
\[
 |W_z-H|_2^2=\frac1N\sum_{h\in G}|\rho_h|^2,\quad
 \|(W_z-H)a_z\|_2^2=\frac1N\sum_{h\in G}|\rho_h|^2|\widehat a_z(h)|^2 .
\]
Since $|\rho_h|\le K+2$, splitting the first sum at
$|\widehat a_z(h)|=\tau\sqrt{n_z}$ gives, for $0<\tau\le1/2$,
\[
 |W_z-H|_2^2\le
 \frac{\|(W_z-H)a_z\|_2^2}{\tau^2 n_z}
 +(K+2)^2\frac{\#\{h\in G:|\widehat a_z(h)|\le\tau\sqrt{n_z}\}}N .
\]
On the retained columns $\Delta_z^2\le8|W_z-H|_2^2+2\epsilon^2$ and
$b_z\le2n_z$. On the excluded columns $\Delta_z^2\le9$.
Writing $\Delta^2=(\Delta_z^2)_{z\in Z_r}$ and summing with weights $\nu_z$
gives
\[
 \langle\Delta^2\rangle_\nu\le
 \frac{16}{\tau^2}
 \left\langle\frac{\|(W_z-H_{\lambda,z})a_z\|_2^2}{b_z}\right\rangle_\nu
 +8(K+2)^2Y_r(\tau)+2\epsilon^2+o(1).
\]
Take $\limsup_{r\to\infty}$, then let $\lambda,\tau,\epsilon$
tend to zero in that order. Equations \eqref{eq:recovery} and
\eqref{eq:smallball} give $\langle\Delta^2\rangle_\nu=o(1)$.

For each $\varepsilon>0$, Lemma~\ref{lem:mass} gives $\delta>0$ such that
$\mdist(p_z,R_K)<\varepsilon$ whenever $\Delta_z\le\delta$ and $r$
is sufficiently large. Otherwise a sequence with $\Delta_z\to0$
would contradict \eqref{eq:mass}. Thus
\[
 \sum_{z\in Z_r}\nu_z\mdist(p_z,R_K)
 \le\varepsilon+\delta^{-2}\langle\Delta^2\rangle_\nu ,
\]
which proves \eqref{eq:rat}.

For \eqref{eq:read} put $\Omega_z=\{j:(j,z)\in\Omega\}\subseteq\mathcal E_z$.
In $\CC^{\mathcal E_z}$ we have $s_z^*(x_{0,z}-c_{0,z}s_z)=0$.
Since $\|s_z\|_2^2\le b_z\le N\nu_z$ by \eqref{eq:counts},
\[
 \begin{aligned}[b]
 \|\mathcal P_\Omega(B-A\Pi)\|_{\mathrm F}^2
 &=\sum_{z\in Z_r}\sum_{j\in\Omega_z}|\beta_z(j)-p_zs_{j,z}|^2
 \le\sum_{z\in Z_r}\|x_{0,z}-p_zs_z\|_2^2\\[7pt]
 &=\sum_{z\in Z_r}\left(\|x_{0,z}-c_{0,z}s_z\|_2^2
        +|c_{0,z}-p_z|^2\|s_z\|_2^2\right)\\[7pt]
 &\le\sum_{z\in Z_r} b_z(d_z+|c_{0,z}-p_z|^2)
 \le N\langle d+\Delta^2\rangle_\nu=o(N).
 \end{aligned}\qedhere
\]
\end{proof}

\subsection{Selecting the partial sum in Proposition~\ref{prop:finite}.}\label{sec:cut}

\begin{proof}[Proof of Proposition~\ref{prop:finite}]
\phantomsection\label{proof:finite}
\outlineentry{3}{proof:finite}{Proof of Proposition 2.1}
Assume \eqref{eq:assumption} for some $K\ge1$. Use the same set $R_K$
from Lemma~\ref{lem:mass} for every $k\ge3$ and $L\ge1$.
Fix an irrational $c\in(0,1)$ and put $E=R_K\cap(c,1]$ and
$\theta=1/\sqrt2$. Since $R_K\subset\mathbb Q$, $E$ is open and closed in $R_K$.

For each $k,L$ choose $D$ in Lemma~\ref{lem:sampling} so that
$\delta_{k,L,D}\le\limsup_{D'\to\infty}\delta_{k,L,D'}+1/L$.
Fix $\op{C}$ as in Section~\ref{sec:rows} and use the order of
Section~\ref{sec:order} for all sufficiently large $r$.
At step $m$ extend the vector $p^{(m)}$ of normalized traces by zero
to $S^r$ and put
$a_m=\sum_{z\in Z_r:\,p_z^{(m)}>c}\nu_z$.
Adding $(\ell,\lambda_z)$ increases only the normalized trace in column
$z$, by $w_\ell/N$. Thus by Lemma~\ref{lem:sampling}(i),
\[
 a_0=0,\quad a_{(2N-1)|Z_r|}=\nu(Z_r)\to1,\quad
 0\le a_{m+1}-a_m\le\max_{z\in Z_r}\nu_z=o(1).
\]
At the first step $m=m(r)$ with $a_m\ge\theta$ we have $a_m=\theta+o(1)$.
Fix this step and write $p=p^{(m)}$.

For $\Psi\in\msupp\mu$ put $p_\Psi=(p_{\Psi v_t})_{t\in T}$.
For $j\in\mathcal I$ let $H_j$ be the annihilator of the subgroup
generated by $\lambda_{z_{j,t}}$, $t\in T$. By \eqref{sa:isolate},
\eqref{eq:rowbound} and the definition of the test rows,
\[
 \left|\sum_{t\in T}B_{j,z_{j,t}}\right|
 =\left|\int_{H_j}(B\chi(y))_j\,dy\right|\le K,\quad
 (\op{C}p_{\Psi_j})_{i_j}=\sum_{t\in T}(A\Pi)_{j,z_{j,t}}.
\]
The $z_{j,t}$ are distinct for each $j$. By Cauchy--Schwarz and \eqref{eq:read},
\[
 \sum_{j\in\mathcal I}V_{i_j}(p,\Psi_j)^2
 \le |T|\sum_{j\in\mathcal I}\sum_{t\in T}|(B-A\Pi)_{j,z_{j,t}}|^2
 =|T|\,\|\mathcal P_\Omega(B-A\Pi)\|_{\mathrm F}^2=o(N).
\]
Since $|\mathcal I|\le N$ and $J,|T|$ are fixed, Cauchy--Schwarz gives
$N^{-1}\sum_{j\in\mathcal I}V_{i_j}(p,\Psi_j)=o(1)$.
By \eqref{eq:emp}, which is uniform in $p$ even when $p$ depends on all rows,
$\int\sum_{i=1}^J V_i(p,\Psi)\,d\mu=o(1)$.

With $p$ fixed, take $\Psi$ with law $\mu$. Put $z_t=\Psi v_t$ and
\[
 Y_\Psi=(\|\op{C}p_\Psi\|_\infty-K)_+
          +\sum_{t\in T}\mdist(p_{z_t},R_K),\quad
 X_\Psi=\frac{\#\{t\in T:p_{z_t}>c\}}{|T|}.
\]
The first term of $Y_\Psi$ is $\max_{1\le i\le J} V_i(p,\Psi)$.
For the second, the definition of $\nu$ and \eqref{eq:rat} give
\[
 \int\sum_{t\in T}\mdist(p_{z_t},R_K)\,d\mu
 =|T|\sum_{z\in Z_r}\nu_z\mdist(p_z,R_K)=o(1),
\]
since $p_z=0\in R_K$ off $Z_r$. Thus $e_r=\int Y_\Psi\,d\mu=o(1)$.
Also $\int X_\Psi\,d\mu=a_m$. By \eqref{sa:variance} with
$f=\ind_{\{p>c\}}$,
\[
 \int |X_\Psi-\theta|^2\,d\mu
 =\int |X_\Psi-a_m|^2\,d\mu+|a_m-\theta|^2
 \le\delta_{k,L,D}+o(1).
\]

Put $q_r=(e_r+1/r)^{-1/2}$. Since $q_r\to\infty$ and $q_r e_r=o(1)$,
averaging gives a $\Psi_r\in\msupp\mu$ such that
\[
 |X_{\Psi_r}-\theta|^2+q_rY_{\Psi_r}
 \le\int\big(|X_\Psi-\theta|^2+q_rY_\Psi\big)\,d\mu
 \le\delta_{k,L,D}+o(1).
\]

For fixed $k,L,D$, pass to a subsequence as $r\to\infty$ with
$p_{\Psi_r}\to f_{k,L}$ in $[0,1]^T$. Since $Y_{\Psi_r}\to0$ and $R_K$
is closed, $f_{k,L}\in R_K^T$ and $\|\op{C}f_{k,L}\|_\infty\le K$.
The gap $\mdist(c,R_K)>0$ gives $|T|X_{\Psi_r}=|f_{k,L}^{-1}(E)|$
for all large $r$. By \eqref{eq:test} and the choices of $\Psi_r$ and $D$,
\[
 \|f_{k,L}\|_{\mathrm{quad}}\le K+1,\quad
 \left|\frac{|f_{k,L}^{-1}(E)|}{|T|}-\theta\right|^2
 \le\delta_{k,L,D}\le\limsup_{D'\to\infty}\delta_{k,L,D'}+1/L .
\]
Taking the limit superior in $L$ and using \eqref{sa:variance}, we obtain
\[
 \limsup_{L\to\infty}\left|\frac{|f_{k,L}^{-1}(E)|}{|T_{k,L}|}-\theta\right|
 \le\left(\limsup_{L\to\infty}\limsup_{D\to\infty}\delta_{k,L,D}\right)^{1/2}
 \ll k^{-1/4}.
\]
Proposition~\ref{thm:rigidity} gives $\theta\in\mathbb Q$, contrary to $\theta=1/\sqrt2$.
\end{proof}

\medskip
\begingroup\small
\pdfbookmark[1]{Use of artificial intelligence}{aideclaration}
\noindent\textbf{Use of artificial intelligence.}
The authors' key idea, which predates their use of AI, was to use the
normalized traces of circulant matrices to prescribe an irrational
limiting proportion that a uniform bound on the partial sums would
force to be rational. Both authors used
ChatGPT (OpenAI) to correct errors and imprecise statements in the initial
draft, shorten proofs, check the final argument, and search for
counterexamples. On ChatGPT's recommendation, the authors replaced two
arguments in Section~\ref{sec:rows} by direct applications of McDiarmid's
bounded differences inequality and a theorem of Erd\H{o}s on sums with
random signs. ChatGPT also supplied the proof of the extension stated
in the remark following Proposition~\ref{thm:rigidity}. The authors
verified this proof in detail before including it.
Although ChatGPT pointed out a more general
result of Green and Tao, the authors
retain the independent proof of Lemma~\ref{ph:weyl} because it uses
only elementary arguments.
Both authors reviewed the manuscript and take full responsibility
for its content.
\par\smallskip

\pdfbookmark[1]{Acknowledgements}{acknowledgements}
\noindent\textbf{Acknowledgements.}
We thank Semyon Yakubovich for drawing our attention to this problem
and for his many technical comments.
\par\smallskip

\pdfbookmark[1]{Declarations}{declarations}
\noindent\textbf{Declarations.}\par
\nopagebreak\smallskip

%\noindent\textbf{Funding.}
%The first author's work was supported by the Funda\c{c}\~ao para a Ci\^encia e a Tecnologia
%(FCT) through the project {Exploring the Foundations: Conjectures and
%Challenges in Special Functions and Orthogonal Polynomials}
%(CEECIND, seventh edition).
%\par\smallskip

\noindent\textbf{Competing interests.}
The authors declare no competing interests.

\endgroup

\renewcommand{\bibliofont}{\footnotesize}
\setlist{itemsep=4pt,topsep=0pt,parsep=0pt}

\end{document}